\documentclass[11pt]{article}
\usepackage{iftex}
\ifPDFTeX\usepackage[T1]{fontenc}\fi
\usepackage[english]{babel}
\usepackage[a4paper,margin=0.9in]{geometry}
\usepackage{amsmath,amssymb,amsthm,mathtools}
\usepackage{microtype}
\usepackage[hidelinks]{hyperref}
\hypersetup{pdftitle={Maximum Cuts and Judicious Bipartitions of 3-Uniform Hypergraphs},
 pdfauthor={Zhanping Yang and Qinghou Zeng}}
\allowdisplaybreaks[2]
\newtheorem{theorem}{Theorem}[section]
\newtheorem{problem}[theorem]{Problem}
\newtheorem{conjecture}[theorem]{Conjecture}
\newtheorem{corollary}[theorem]{Corollary}
\newtheorem{lemma}[theorem]{Lemma}
\newtheorem{claim}[theorem]{Claim}
\newtheorem{proposition}[theorem]{Proposition}
\newcommand{\E}{\mathbb E}
\newcommand{\PP}{\mathbb P}
\newcommand{\op}{o_{\mathbb P}}
\newcommand{\Op}{O_{\mathbb P}}
\newcommand{\one}{\mathbf 1}
\newcommand{\dd}{\bar d}
\newcommand{\wn}{\lVert w\rVert_2}
\newcommand{\dn}{\lVert d\rVert_2}
\newcommand{\sgn}{\operatorname{sgn}}
\newcommand{\Frob}{\mathrm F}

\title{Maximum Cuts and Judicious Bipartitions of 3-Uniform Hypergraphs}
\author{
	Zhanping Yang\thanks{Center for Discrete Mathematics, Fuzhou University, Fuzhou, Fujian 350108, China. Email: \texttt{yangzp@fzu.edu.cn}.}
	\and
	Qinghou Zeng\thanks{Corresponding author. Center for Discrete Mathematics, Fuzhou University, Fuzhou, Fujian 350108, China. Research supported by National Key R\&D Program of China (Grant No. 2023YFA1010202) and National Natural Science Foundation of China (Grant No. 12371342). Email: \texttt{zengqh@fzu.edu.cn}.}
}
\date{}
\begin{document}
\maketitle
\begin{abstract}
Bollob\'as and Scott conjectured that, apart from finitely many exceptions, every $3$-uniform hypergraph with $m$ edges has a bipartition in which each part contains at most $m/8$ edges. In this paper, we prove a stronger result that, for sufficiently large $m$, every  $3$-uniform hypergraph with $m$ edges has a bipartition in which each part contains at most $m/8-(\sqrt[3]{6}/16-o(1))m^{1/3}$ edges. This is asymptotically best possible, as shown by $K_{2k+1}^{(3)}$. We obtain  this result by extending a theorem of Alon, Bollob\'as, Krivelevich and Sudakov on judicious bipartitions of graphs with large cuts to $3$-uniform hypergraphs, which also answers a question of Scott.
\end{abstract}


\section{Introduction}
Let $G$ be a simple graph with $m$ edges. For a bipartition $V(G)=X\cup Y$, let $e(X)$ and $e(Y)$ denote the numbers of edges contained in $X$ and $Y$, respectively, and let $e(X,Y)$ denote the number of edges joining the two parts. Define $f(G)=\max_{X\cup Y=V(G)}e(X,Y)$. The maximum cut problem is to determine lower bounds for $f(G)$. Edwards \cite{Edwards1973,Edwards1975} proved that every graph $G$ with $m$ edges satisfies $f(G)\ge m/2+(\sqrt{8m+1}-1)/8$ and that every connected graph $G$ with $n$ vertices and $m$ edges satisfies $f(G)\ge m/2+(n-1)/4$. Both bounds are tight for complete graphs of odd order. A shorter proof was given by Erd\H{o}s, Gy\'arf\'as and Kohayakawa \cite{ErdosGyarfasKohayakawa1997}. Answering a question of Erd\H{o}s \cite{Erdos1995}, Alon \cite{Alon1996} proved that, when $m=2r^2$ for sufficiently large $r$, every graph with $m$ edges satisfies $f(G)\ge m/2+\sqrt{m/8}+\Omega(m^{1/4})$. Moreover, every triangle-free graph with $m$ edges satisfies $f(G)\ge m/2+\Omega(m^{4/5})$. Maximum $k$-cuts have also been studied by Bollob\'as and Scott \cite{BollobasScott2002MaxCut,BollobasScott2002Problems,BollobasScott2010} and Scott \cite{Scott2005} for a survey. 

Another related problem is to find a bipartition in which the larger of the two internal edge counts is as small as possible. Bollob\'as and Scott \cite{BollobasScott1993} introduced the parameter $g(G)=\min_{X\cup Y=V(G)}\max\{e(X),e(Y)\}$ and called a bipartition attaining this minimum a judicious bipartition. Bollob\'as and Scott \cite{BollobasScott1999} proved that every graph $G$ with $m$ edges has a bipartition $V(G)=V_1\cup V_2$ such that
\[
\max\{e(V_1),e(V_2)\}\le\frac{m}{4}+\sqrt{\frac{m}{32}+\frac{1}{256}}-\frac{1}{16}\quad\text{and}\quad e(V_1,V_2)\ge\frac{m}{2}+\sqrt{\frac{m}{8}+\frac{1}{64}}-\frac{1}{8}.
\]
Both bounds are tight for complete graphs of odd order. Xu and Yu \cite{XuYu2009,XuYu2011} extended these results to $k$-partitions, showing that every graph $G$ with $m$ edges has a $k$-partition $V(G)=V_1\cup\cdots\cup V_k$ such that
\[
\max_{1\le i\le k}e(V_i)\le \frac{m}{k^2}+\frac{k-1}{2k^2}\left(\sqrt{2m+\frac14}-\frac12\right),\quad e(V_1,\ldots,V_k)\ge \frac{k-1}{k}m+\frac{k-1}{2k}\sqrt{2m+\frac14}-O(k).
\]
Ma and Yu~\cite{MaYu2016} showed that, for $m=s^2/2$ with $s$ sufficiently large and even, there exists a bipartition satisfying $\max\{e(V_1),e(V_2)\}\le m/4+\sqrt{ m/{32}}-\Omega(m^{1/4})$. Hou and Zeng \cite{HouZeng2017} extended this result to
$k$-partitions for every fixed $k\ge2$. Further results on judicious partitions of graphs were obtain by Bollob\'as and Scott~\cite{BollobasScott2004} and Ma, Yen and Yu~\cite{MaYenYu2010}. 

Judicious partitions have also been studied for hypergraphs. Bollob\'as and Scott \cite{BS} proved that every $3$-uniform hypergraph with $m$ edges has a $k$-partition in which each part contains at most $m/k^3+O_k(m^{6/7})$ edges. They also proposed the following conjecture for uniform hypergraphs.
\begin{conjecture}[\textbf{Bollob\'as and Scott} \cite{BS,BollobasScott2002Problems,Scott2005}]
	Let $r\ge3$ and $k\ge2$ be fixed integers. Then every $r$-uniform hypergraph with $m$ edges has a vertex-partition into $k$ classes, each of which contains at most ${m}/{k^r}+o(m)$ edges.
\end{conjecture}
For general $r\ge3$, Hou, Wu and Yan~\cite{HWY2016} proved that every $r$-uniform hypergraph with $m$ edges has a $k$-partition satisfying
\[
\max_{1\le i\le k}e(V_i)\le\frac{m}{(k-1)^r+\sqrt r(k-1)^{r/2}}+o(m).
\]
See also \cite{BS2000,H2012,H2014} for further results on judicious partitions of hypergraphs. For $3$-uniform hypergraphs, Scott~\cite{Scott2005} asked whether the error term $O_k(m^{6/7})$ could be improved to $O_k(m^{2/3})$. Lin and Zeng~\cite{LZ} recently answered this question by proving that every $3$-uniform hypergraph with $m$ edges has a $k$-partition satisfying $\max_{1\le i\le k}e(V_i)
\le{m}/{k^3}+O_k(m^{2/3})$. For bipartitions, Bollob\'as and Scott~\cite{BS,Scott2005} proposed the following stronger conjecture.
\begin{conjecture}[\bf Bollob\'as and Scott \cite{BS,Scott2005}]
	Every $r$-uniform hypergraph with $m$ edges, where $r\ge3$, has a bipartition in which each part spans at most $m/2^r$ edges.
\end{conjecture}
Bollob\'as and Scott \cite{BS,Scott2005} noted that the conjecture fails for $r=2$, since $g(G)\ge m/4+\Omega(\sqrt m)$ for some graphs. They also suggested that, for $r\ge3$, there may be only finitely many counterexamples if the conjecture is false. The Fano plane, with $m=7$ and $g(H)=1>m/8$, is a counterexample for $r=3$. In this paper, we confirm the conjecture for $r=3$ and sufficiently large $m$ by proving the following stronger result.
\begin{theorem}\label{thm:sharp}
	For every $\varepsilon>0$, there exists an integer $m_0=m_0(\varepsilon)$ such that every simple $3$-uniform hypergraph $H$ with $m\ge m_0$ edges has a bipartition $V(H)=X\cup Y$ satisfying
	\begin{equation}\label{eq:sharp}
		\max\{e(X),e(Y)\}\le
		\frac m8-\left(\frac{\sqrt[3]{6}}{16}-\varepsilon\right)m^{1/3}.
	\end{equation}
	This bound is asymptotically tight for $K_{2k+1}^{(3)}$.
\end{theorem}
To prove Theorem~\ref{thm:sharp}, we extend the following theorem of Alon, Bollob\'as, Krivelevich and Sudakov~\cite{AlonBollobasKrivelevichSudakov2003} to $3$-uniform hypergraphs and answer a question of Scott~\cite{Scott2005}.
\begin{theorem}[\textbf{Alon--Bollob\'as--Krivelevich--Sudakov} \cite{AlonBollobasKrivelevichSudakov2003}]\label{thm:ABKS}
	Let $G$ be a graph with $m\ge1$ edges and $f(G)=m/2+\delta$.
	If $\delta\le m/30$, then
	\[
	g(G)\le\frac m4-\frac\delta2+\frac{10\delta^2}{m}+3\sqrt m .
	\]
	If $\delta\ge m/30$ and $m$ is sufficiently large, then
	$g(G)\le m/4-m/100$.
\end{theorem}
Theorem~\ref{thm:ABKS} shows that a larger maximum cut leads to a smaller upper bound on the larger internal edge count. Motivated by this result, Scott \cite{Scott2005} posed the following problem of extending Theorem~\ref{thm:ABKS} to $3$-uniform hypergraphs.
\begin{problem}[\textbf{Scott} \cite{Scott2005}]
	Prove a version of Theorem~\ref{thm:ABKS} for $3$-uniform hypergraphs.
\end{problem}
Throughout the paper, let $H$ be a simple $3$-uniform hypergraph with $m\ge1$ edges. For a bipartition $V(H)=X\cup Y$, let $f(H)$ denote the maximum number of edges meeting both parts, and let $g(H)$ denote the minimum possible value of $\max\{e(X),e(Y)\}$ over all bipartitions of $V(H)$. Clearly, $2g(H)\ge m-f(H)$. A random bipartition has expected cut size $3m/4$. Writing $f(H)=3m/4+\delta$, Conlon, Fox, Kwan and Sudakov \cite{CFKS} proved that ${(\sqrt{24m+1}-1)}/{16}\le\delta\le m/4$. We answer Scott's problem by giving upper bounds on $g(H)$ in terms of $m$ and $\delta$ for sufficiently large $m$.
\begin{theorem}\label{thm:scott}
Let $H$ be a simple $3$-uniform hypergraph with $m$ edges and $f(H)=3m/4+\delta$. For every fixed $0<\eta\le1/4$ and all sufficiently large $m$, we have
\begin{equation}\label{eq:cases}
 g(H)\le
 \begin{cases}
 \displaystyle\frac m8-\left(\frac{\sqrt6}{16}-o(1)\right)\sqrt m,
    &\displaystyle\frac{\sqrt{24m+1}-1}{16}\le\delta\ll m^{2/3},\\[6pt]
 \displaystyle\frac m8-\left(\frac{\sqrt[3]{6}}{16}-o(1)\right)m^{1/3},
    &\delta=\Theta(m^{2/3}),\\[6pt]
 \displaystyle\frac m8-\left(\frac23-o(1)\right)\frac{\delta^{3/2}}{\sqrt m},
    &m^{2/3}\ll\delta\ll m,\\[6pt]
 \displaystyle\frac m8-\frac{\eta^3}{48}m,
    &\eta m\le\delta\le m/4 .
 \end{cases}
\end{equation}
The constants $\sqrt6/16$, $\sqrt[3]{6}/16$ and $2/3$ in the first three cases, respectively, are asymptotically best possible.
\end{theorem}
The paper is organized as follows. In Section \ref{sec:Random bipartitions and vertex degrees}, we obtain several upper bounds on $g(H)$ using random bipartitions and establish a structural lemma on vertex degrees and codegrees. In Section \ref{sec:Exchanging vertices in pairs}, we use random matchings to exchange vertices between the two parts and obtain further bounds on the internal edge counts. These results are then used in Section \ref{sec:proof of theorem} to prove Theorems~\ref{thm:sharp} and~\ref{thm:scott}. We also give constructions showing that the bounds in the first three cases of Theorem~\ref{thm:scott} are asymptotically tight.

\section{Random bipartitions and vertex degrees}\label{sec:Random bipartitions and vertex degrees}
In this section, we establish several upper bounds on $g(H)$ using random bipartitions. We also study the degrees and codegrees of $H$ and show that, under certain conditions, almost all edges are contained in a set of vertices with nearly equal degrees. These results will be used in Sections \ref{sec:Exchanging vertices in pairs} and \ref{sec:proof of theorem}.

Write $d_i$ for the degree of vertex $i$ and $\Delta(H)$ for the maximum degree. Let $w_{ij}$ be the number of edges containing $i,j$ for $i\ne j$. Put $w_{ii}=0$. Thus $\sum_i d_i=3m$ and $\sum_jw_{ij}=2d_i$. For a vector $x$ indexed by $V(H)$, put
\[
 L(x)=\sum_i d_ix_i,\qquad Q(x)=\sum_{i<j}w_{ij}x_ix_j,\qquad
 T(x)=\sum_{\{i,j,k\}\in E(H)}x_ix_jx_k .
\]
If vertices are placed in $X$ independently with probabilities
$(1+x_i)/2$ and $Y=V(H)\setminus X$, expansion over the edges gives
\[
 8\E e(X)=m+Q(x)+L(x)+T(x),\quad
 8\E e(Y)=m+Q(x)-L(x)-T(x).
\]
For $x_i=\pm1$ we have $4e(X,Y)=3m-Q(x)$. Since $Q$ is multilinear,
\begin{equation}\label{eq:score}
 8g(H)-m=\min_{x_i=\pm1}\big\{Q(x)+|L(x)+T(x)|\big\},\qquad
 \min_{|x_i|\le1}Q(x)=-4\delta .
\end{equation}
Write $\partial_i$ for differentiation in the $i$th coordinate. For a function on sign vectors we use the same notation for half its value at $x_i=1$ minus half its value at $x_i=-1$. These definitions agree for multilinear polynomials.

Fix $\zeta\in\{-1,1\}^{V(H)}$ minimizing $Q$. Changing the sign of $\zeta_i$ gives $\zeta_i\partial_iQ(\zeta)\le0$, hence $2|L(\zeta)|=|\sum_i\partial_iQ(\zeta)|\le-2Q(\zeta)=8\delta$. Also $|L(\zeta)+T(\zeta)|\le m-4\delta$. For $z=a\one+s\zeta$ we have
\begin{equation}\label{eq:means}
\begin{aligned}
 L(z)&=3ma+sL(\zeta),\qquad Q(z)=3ma^2+2asL(\zeta)-4s^2\delta,\\
 T(z)&=ma^3+a^2sL(\zeta)-4as^2\delta+s^3T(\zeta).
\end{aligned}
\end{equation}

\subsection{A bound for every number of edges}\label{subsec:A bound for every number of edges}
\begin{lemma}\label{lem:rounding}
Let $S\subseteq V(H)$ and let $V(H)=X\sqcup Y$ be a random bipartition in which each vertex $i$ belongs to $X$ independently with probability $p_i$. Then the probabilities of vertices in $S$ can be chosen in $\{0,1\}$, with at most one exception, without increasing either $\E e(X)$ or $\E e(Y)$ and without changing the probabilities outside $S$. Moreover, if $p_j\in\{0,1\}$ for every $j\ne i$, then
\[
g(H)\le\max\{\E e(X),\E e(Y)\}+\frac{d_i}{4}.
\]
\end{lemma}
\begin{proof}[\bf Proof]
For each $i\in V(H)$, put
\[
a_i=\sum_{\{i,u,v\}\in E(H)}p_up_v,
\qquad
b_i=\sum_{\{i,u,v\}\in E(H)}(1-p_u)(1-p_v).
\]
Clearly, $a_i+b_i\le d_i$. Let $i,j\in S$ with $0<p_i,p_j<1$. If $a_i=0$, we may set $p_i=1$ without increasing either expectation. Thus we may assume that $a_i,a_j>0$ and, by symmetry, $a_ib_j\le a_jb_i$. Replace $p_i,p_j$ by $p_i+ta_j,p_j-ta_i$, respectively, where $t=\min\left\{{(1-p_i)}/{a_j},{p_j}/{a_i}\right\}$. 

Since every edge containing both $i$ and $j$ contributes a nonpositive quadratic term in $t$, the changes in $\E e(X)$ and $\E e(Y)$ are at most $t(a_ia_j-a_ja_i)=0$ and $t(a_ib_j-a_jb_i)\le0$ respectively. As at least one of the two probabilities now belongs to $\{0,1\}$, the first assertion follows by repetition. If $p_j\in\{0,1\}$ for every $j\ne i$, then placing $i$ in the better of the two parts gives
\begin{align*}
	g(H)
&\le\max\{\E e(X),\E e(Y)\}
+\min\{(1-p_i)a_i,p_ib_i\}\\
&\le\max\{\E e(X),\E e(Y)\}
+p_i(1-p_i)(a_i+b_i)\\
&\le\max\{\E e(X),\E e(Y)\}
+\frac{d_i}{4}.
\end{align*}
This completes the proof.
\end{proof}

\begin{lemma}\label{prop:linear}
Let $H$ be a simple $3$-uniform hypergraph with $m\ge1$ edges and $f(H)=3m/4+\delta$. Then
\[
 g(H)\le\frac m8-\frac{\delta^3}{24m^2}+\frac54m^{2/3}.
\]
\end{lemma}
\begin{proof}[\bf Proof]
	We distinguish two cases according to the
	maximum degree of $H$.
	
	\medskip
	\noindent
	{\bf Case 1.}
	$\Delta(H)\le\delta^{3/2}/\sqrt m$.
	
	Let $s^2=2\sqrt{\delta/m}/3$ and put $z=a\mathbf1+s\zeta$. Since $\delta\le m/4$, we have $|z_i|\le3s/2<1$ whenever $|a|\le s/2$. Moreover,
	\begin{equation*}
|L(s\zeta)+T(s\zeta)|\le(s-s^3)|L(\zeta)|+s^3|L(\zeta)+T(\zeta)|\le sm.
	\end{equation*}
	Since $\frac{d}{da}(L(z)+T(z))=3m+Q(z)\ge2m$, there exists $a\in[-s/2,s/2]$ such that $L(z)+T(z)=0$. By \eqref{eq:means}, $|L(z)|=|T(z)|\le2ms^3$. Hence
	\begin{equation*}
	Q(z)=\frac{L(z)^2-s^2L(\zeta)^2}{3m}-4s^2\delta\le\frac43ms^6-4s^2\delta\le-\frac{9\delta^{3/2}}{4\sqrt m}.
	\end{equation*}
Assign each vertex $i$ independently to $X$ with probability $(1+z_i)/2$ and to $Y$ otherwise. Then $\E e(X)=\E e(Y)={(m+Q(z))}/8$. Applying Lemma~\ref{lem:rounding} to $V(H)$, we obtain
\begin{equation*}
g(H)\le\frac{m+Q(z)}8+\frac{\Delta(H)}4\le\frac m8-\frac{\delta^{3/2}}{32\sqrt m}\le\frac m8-\frac{\delta^3}{24m^2},
\end{equation*}
	
	\medskip
	\noindent
	{\bf Case 2.}
	$\Delta(H)>\delta^{3/2}/\sqrt m$.
	
	Let $v$ be a vertex of maximum degree. Put $v$ in $X$ and assign each remaining vertex independently to $X$ with probability $	y={(3m-2\Delta(H))}/{(6m-2\Delta(H))}$ and to $Y$ otherwise. Counting separately the edges containing $v$, we have
	\begin{equation*}
\E e(X)=\Delta(H)y^2+(m-\Delta(H))y^3,\qquad \E e(Y)=(m-\Delta(H))(1-y)^3.
	\end{equation*}
	By the choice of $y$,
	\[
	\E e(X)-\E e(Y)
	=\frac{m\Delta(H)^3}
	{2(3m-\Delta(H))^3}\ge0.
	\]
	Since $\Delta(H)\le m$, it follows that
	\begin{equation}\label{eq:large-degree}
			\max\{\E e(X),\E e(Y)\}=\frac m8-
			\frac{m\Delta(H)^2(9m-5\Delta(H))}
			{8(3m-\Delta(H))^3}\le\frac m8-\frac{\Delta(H)^2}{24m}.
	\end{equation}
	
	Let $S=\{i\in V(H):d_i>3m^{2/3}\}$. Since $\sum_i d_i=3m$, we have $|S|\le m^{1/3}$. By Lemma~\ref{lem:rounding}, we may assume that $p_i\in\{0,1\}$ for all but at most one vertex of $S$, without increasing either expectation. Suppose that $p_i=x\in(0,1)$ for some $i\in S$. Temporarily delete all edges of $H[S]$ containing $i$. Since $H$ is simple, at most $\binom{|S|-1}{2}\le m^{2/3}/2$ edges are deleted.
	
	Let $F(x,y)$ and $G(x,y)$ denote the expected numbers of edges in $X$ and $Y$, respectively, in the remaining hypergraph, where $y$ is the
	common probability of the vertices outside $S$. Clearly, $F_x,F_y\ge0$ and $G_x,G_y\le0$. If $F_x=0$, setting $x=1$ does not increase either expectation. Otherwise, vary $(x,y)$ along a line in one of the two directions $\pm(F_y,-F_x)$ where the derivatives are evaluated at the initial point. Choose the sign so that initially $G'\le0$. Then $F'=0$ initially and $x'y'\le0$ along the line. Every remaining edge containing $i$ meets $V(H)\setminus S$. Thus every term of $F$ involving $x$ is either $xy$ or $xy^2$. Since $F$ has degree at most three and nonnegative coefficients, we have $F_{xx}=0$, $yF_{xy}\ge F_x$ and $yF_{yy}\le2F_y$. Consequently,
	\begin{equation*}
	yF''=2x'y'yF_{xy}+(y')^2yF_{yy}\le2x'y'F_x+2(y')^2F_y=2y'F'.
	\end{equation*}
Hence $(F'/y^2)'\le0$. Interchanging $X$ and $Y$ gives $(G'/(1-y)^2)'\le0$. It follows that neither expectation increases until $(x,y)$ reaches the boundary of $[0,1]^2$.
	
	If $y$ reaches $0$ or $1$ first, set $x=1-y$. Since every remaining edge containing $i$ meets $V(H)\setminus S$, no such edge lies entirely in either part. Thus all vertices of $S$ now have probabilities in $\{0,1\}$. Restore the deleted edges and apply Lemma~\ref{lem:rounding} to $V(H)\setminus S$. Since $d_i\le3m^{2/3}$ for every $i\notin S$, it follows from \eqref{eq:large-degree} that
	\begin{equation*}
		g(H)\le\frac m8-\frac{\Delta(H)^2}{24m}+\frac12m^{2/3}+\frac34m^{2/3}\le\frac m8-\frac{\delta^3}{24m^2}+\frac54m^{2/3}.
	\end{equation*}
	This completes the proof.
\end{proof}
For $\delta\ge\eta m$ and $m^{1/3}\ge60/\eta^3$, Lemma~\ref{prop:linear} gives
\[
g(H)\le\frac m8-\frac{\eta^3m}{24}+\frac54m^{2/3}\le\frac m8-\frac{\eta^3m}{48}.
\]

\subsection{Moment estimates}\label{subsec:Moment estimates}
For a random variable $P$, write $\|P\|_q=(\E|P|^q)^{1/q}$. For $v>0$, we write $P=O_{\mathbb P}(v)$ if $P/v$ is bounded in probability and $P=o_{\mathbb P}(v)$ if $P/v$ converges to zero in probability.

\begin{lemma}\label{lem:moment}
Let $\xi_1,\ldots,\xi_n$ be independent random variables with $\PP(\xi_i=1)=\PP(\xi_i=-1)=1/2$ for each $i\in[n]$. If $P=P(\xi_1,\ldots,\xi_n)$ is a multilinear polynomial of degree at most $k$, then $\E P^4\le9^k(\E P^2)^2$ and $\E|P|\ge3^{-k}\|P\|_2$. Moreover, if the above assumptions hold conditionally on $\mathcal D$, then for every $t>0$,
\begin{equation}\label{eq:cond}
	\PP\big(\E[P^2\mid\mathcal D]>2t^2\big)
	\le4\cdot9^k\PP(|P|>t).
\end{equation}
\end{lemma}
\begin{proof}[\bf Proof]
We first prove the fourth moment bound by induction on $n$. The constant case is trivial. Write $P=U+\xi_nV$, where $U,V$ do not involve $\xi_n$ and $\deg V\le k-1$. By Cauchy--Schwarz and induction,
\[
	\E P^4
	=\E U^4+6\E(U^2V^2)+\E V^4
	\le\left(\sqrt{\E U^4}
	+3\sqrt{\E V^4}\right)^2
	\le9^k(\E U^2+\E V^2)^2
	=9^k(\E P^2)^2.
\]
The second inequality follows from H\"older's inequality and $\|P\|_2^3\le\E|P|\,\|P\|_4^2\le3^k\E|P|\,\|P\|_2^2$. For every $t>0$, by Cauchy--Schwarz,
\[
	\E[P^2\mid\mathcal D]
	\le t^2+
	\sqrt{\E[P^4\mid\mathcal D]
		\PP(|P|>t\mid\mathcal D)}
	\le t^2+3^k\E[P^2\mid\mathcal D]
	\sqrt{\PP(|P|>t\mid\mathcal D)}.
\]
Hence $\mathbf1_{\{\E[P^2\mid\mathcal D]>2t^2\}}\le4\cdot9^k\PP(|P|>t\mid\mathcal D)$. Taking expectations proves \eqref{eq:cond}.
\end{proof}

We write $\dn^2=\sum_i d_i^2$, $\wn^2=\sum_{i<j}w_{ij}^2$ and $\dd=\dn^2/(3m)$. Thus $\dd$ is the expected degree of a vertex chosen uniformly from a uniformly chosen edge.
\begin{lemma}\label{lem:scale}
We have $\dd\le16\delta$ and $\wn\le72\delta$.
\end{lemma}
\begin{proof}[\bf Proof]
Let $\xi_i$ be independent with $\PP(\xi_i=1)=\PP(\xi_i=-1)=1/2$. Then $\E Q(\xi)=0$, $\|Q(\xi)\|_2=\wn$ and $\|L(\xi)\|_2=\dn$. Since $|L(\xi)|\le3m$, \eqref{eq:score} gives
\[
 Q(\xi)-\frac{L(\xi)^2}{3m}=4Q\left(\frac{\xi-L(\xi)\one/(3m)}2\right)\ge-16\delta.
\]
Taking expectations gives the first bound. For the second, Lemma~\ref{lem:moment} gives $\wn/9\le\E|Q(\xi)|=2\E\max\{-Q(\xi),0\}\le8\delta$.
\end{proof}

\subsection{Random bipartitions and internal edges}\label{subsec:Random bipartitions and internal edges}
Throughout the remainder of this section and Section~\ref{sec:Exchanging vertices in pairs}, we assume that $\delta=o(m)$. By Lemma~\ref{lem:scale}, we have $\dd+\wn=o(m)$.
\begin{lemma}\label{lem:balance}
Let $x\in[-1,1]^{V(H)}$ satisfy $L(x)+T(x)=0$ and $\max_i|x_i|\le s=o(1)$. Then
\begin{equation}\label{eq:balance}
	8g(H)-m\le Q(x)+O\left(
	\sqrt{\dd}
	+\sqrt{\tfrac{\dd}{m}}
	\bigl(s+\sqrt{\tfrac{\dd}{m}}\bigr)\wn
	+\dd\bigl(s+\sqrt{\tfrac{\dd}{m}}\bigr)^2
	\right).
\end{equation}
\end{lemma}
\begin{proof}[\bf Proof]
	For $|a|\le1/2$, put $z=x+a\one$ and let $X_i$, $i\in V(H)$, be independent random variables with $\PP(X_i=1)=(1+z_i)/2$ and $\PP(X_i=-1)=(1-z_i)/2$. Let $V_+=\{i:X_i=1\}$ and $V_-=\{i:X_i=-1\}$. Since $L(X)+T(X)=4(e(V_+)-e(V_-))$ put $F=1$ if $e(V_+)\ge e(V_-)$ and $F=-1$ otherwise. Since $L(x)+T(x)=0$ and $\frac{d}{da}(L(z)+T(z))=3m+Q(z)\ge2m$, we have $|L(z)+T(z)|\ge2m|a|$. Changing the sign of $X_i$ changes $L(X)+T(X)$ by at most $4d_i$. By the bounded differences inequality and $\sum_i d_i^2=3m\dd$,
	\begin{equation}\label{eq:tail}
		\PP(F\ne\sgn a)
		\le2\exp(-cma^2/\dd)
	\end{equation}
	for some absolute constant $c>0$, where $\sgn 0=1$.
	
	For each $i\in V(H)$, let $X^{i,0}$ be obtained from $X$ by replacing $X_i$ with zero. Put $A_i=Q(X^{i,0})+d_i+\partial_iT(X)$ and $K_i=(L+T)(X^{i,0})+\partial_iQ(X)$. Since $d_i+\partial_iT(X)\ge0$, we have $P_i=\partial_iF\in\{0,1\}$. If $P_i=1$, then the two bipartitions obtained by assigning $X_i=1$ and $X_i=-1$ give the values $A_i+K_i$ and $A_i-K_i$ of $Q+|L+T|$, respectively. Thus, by \eqref{eq:score},
	\begin{equation}\label{eq:adjacent-score}
		A_i-\lambda K_i\ge A_i-|K_i|\ge8g(H)-m
	\end{equation}
	whenever $P_i=1$ and $|\lambda|\le1$. Let $\lambda=a+{2L(x)}/{(3m+Q(x))}$ and $R=Q-\lambda(L+T)$. Then $|\lambda|\le1$ for all sufficiently large $m$ and $(R(z))'=0$ at $a=0$, where primes denote differentiation with respect to $a$. We claim that
	\begin{equation}\label{eq:diff}
		\big(\E[R(X)F]\big)'+\E[GF]=\sum_i\E[P_i(A_i-\lambda K_i)],
	\end{equation}
	where
	\[
	G=4T(X)+\sum_i(\lambda-z_i)\frac{d_i+\partial_iT(X)-X_i\partial_iQ(X)}{1+z_iX_i}.
	\]
	Indeed, for any function $U$ on $\{-1,1\}^{V(H)}$, we have $\E[\partial_iU(X)]=\E\left[{X_iU(X)}/{(1+z_iX_i)}\right]$. Since $\lambda'=1$ and neither $A_i$ nor $K_i$ depends on $X_i$, it follows that
	\[
		\sum_i\E[P_i(A_i-\lambda K_i)]-\big(\E[R(X)F]\big)'=\E[(L(X)+T(X))F]+\sum_i\E\left[\frac{X_i(A_i-\lambda K_i-R(X))F}{1+z_iX_i}\right].
	\]
	By direct calculation,
	\[
		\frac{X_i(A_i-\lambda K_i-R(X))}{1+z_iX_i}=\left(X_i+\frac{\lambda-z_i}{1+z_iX_i}\right)\bigl(d_i+\partial_iT(X)-X_i\partial_iQ(X)\bigr).
	\]
	Since $\sum_i X_i\partial_iT(X)=3T(X)$ and $\sum_i\partial_iQ(X)=2L(X)$, we obtain \eqref{eq:diff}.
	
	Taking $F\equiv1$ in the above calculation, we obtain $\E G=-(R(z))'$. Hence $\E G=0$ at $a=0$ and $(\E G)'=2Q(z)+2\lambda L(z)$. Put $r=s+|a|$. Since $|z_i|\le r$ and $|\lambda|=O(r)$, we have
	\begin{equation}\label{eq:Gest}
		|\E G|=O(m|a|r^2),\qquad
		\|G-\E G\|_2
		=O(\sqrt m+r\wn+r^2\dn).
	\end{equation}
	To see the second estimate, note that
	\[
	d_i+\partial_iT(X)-X_i\partial_iQ(X)=\sum_{\{i,j,k\}\in E(H)}(1-X_iX_j)(1-X_iX_k).
	\]
	Using $(1+z_iX_i)^{-1}=(1-z_iX_i)/(1-z_i^2)$ and expanding $G$ in the variables $X_i-z_i$, each edge contributes $O(1)$, $O(r)$ and $O(r^2)$ to the cubic, quadratic and linear coefficients, respectively. Since each pair $\{i,j\}$ lies in $w_{ij}$ edges and each vertex $i$ lies in $d_i$ edges, orthogonality gives
	\[
	\E(G-\E G)^2=O\left(m+r^2\sum_{i<j}w_{ij}^2+r^4\sum_i d_i^2\right).
	\]
	
	Since $(\E F)'=\sum_i\E P_i$, it follows from \eqref{eq:adjacent-score} and \eqref{eq:diff} that $(8g(H)-m)(\E F)'\le\big(\E[R(X)F]\big)'+\E[GF]$. Integrating over $[-1/2,1/2]$ and using \eqref{eq:tail}, we obtain
	\[
		8g(H)-m\le\frac12\big[\E[R(X)F]\big]_{-1/2}^{1/2}+\frac12\int_{-1/2}^{1/2}\E[GF]\,da
		+O(me^{-cm/\dd}).
	\]
	Replacing $F$ by $\sgn a$ and using $\E G=-(R(z))'$ gives
	\[
	\frac12[R(z)\sgn a]_{-1/2}^{1/2}-\frac12\int_{-1/2}^{1/2}(R(z))'\sgn a\,da=Q(x),
	\]
	since $L(x)+T(x)=0$. By Cauchy--Schwarz, \eqref{eq:tail} and \eqref{eq:Gest}, the total error is at most a constant times
	\begin{equation}\label{eq:balance-error}
		me^{-cm/\dd}+\int_{-1/2}^{1/2}\left(m|a|r^2+\sqrt m+r\wn+r^2\dn\right)e^{-cma^2/\dd}\,da,
	\end{equation}
	where $c>0$ may be decreased if necessary. Substituting $a=u\sqrt{\dd/m}$ in \eqref{eq:balance-error} and using $\dn^2=3m\dd$ and $me^{-cm/\dd}=O(\dd^2/m)$ gives \eqref{eq:balance}.
\end{proof}

\begin{corollary}\label{lem:tilt}
If $\delta=o(m)$ and $\sum_i d_i^2=o(m\delta)$, then
\[
 g(H)\le\frac m8-\left(\frac23-o(1)\right)\frac{\delta^{3/2}}{\sqrt m}.
\]
\end{corollary}
\begin{proof}[\bf Proof]
	Let $s=(4\delta/m)^{1/4}$. Since $s=o(1)$, $|L(\zeta)|\le4\delta$ and $|T(\zeta)|\le m$, we have $|L(s\zeta)+T(s\zeta)|\le4s\delta+ms^3\le2ms^3$. As in the proof of Lemma~\ref{prop:linear}, there exists $b\in[-s^3,s^3]$ such that $x=b\one+s\zeta$ satisfies $L(x)+T(x)=0$. Thus $|L(x)|=|T(x)|\le m(s+s^3)^3=(1+o(1))ms^3$. By \eqref{eq:means},
	\[
		Q(x)=\frac{L(x)^2-s^2L(\zeta)^2}{3m}-4s^2\delta\le\left(\frac13+o(1)\right)ms^6-ms^6=-\left(\frac23-o(1)\right)ms^6.
	\]
	By assumption, $\dd=o(\delta)=o(ms^4)$. Moreover, since $w_{ij}^2\ge w_{ij}$, Lemma~\ref{lem:scale} gives $\sqrt{3m}\le\wn=O(\delta)=O(ms^4)$. Hence $\sqrt{\dd/m}=o(s^2)$ and $\max_i|x_i|\le2s$. Applying Lemma~\ref{lem:balance}, we obtain
	\[
		8g(H)-m\le Q(x)+O\left(\sqrt{\dd}+s\sqrt{\tfrac{\dd}{m}}\wn+s^2\dd\right)\le-\left(\frac23-o(1)\right)ms^6.
	\]
	The result follows from $ms^6=8\delta^{3/2}/\sqrt m$.
\end{proof}

\subsection{Bipartitions induced by a random vertex ordering}\label{subsec:Bipartitions induced by a random vertex ordering}
Let $U_i$, $i\in V(H)$, be independent random variables uniformly distributed on $[-1,1]$. For each $a\in[-1,1]$, consider the bipartition $V(H)=\{i:U_i\le a\}\sqcup\{i:U_i>a\}$ and let $X_i(a)=2\one_{\{U_i\le a\}}-1$. As $a$ increases, the number of edges in the first part is nondecreasing and that in the second part is nonincreasing.

Let $p$ be the first vertex in the ordering induced by the $U_i$ for which the first part spans at least as many edges as the second part. Put $\tau=U_p$, $X^-=X(\tau-)$, $X^+=X(\tau)$ and $\xi=X(0)$. Thus $(L+T)(X^-)<0\le(L+T)(X^+)$. Let $A=A_p$ and $K=K_p$ be as defined in the proof of Lemma~\ref{lem:balance}, evaluated at these two bipartitions. Then $Q(X^\pm)+|(L+T)(X^\pm)|=A\pm K$.
\begin{lemma}\label{lem:freeze}
	Let $F(a)=\sgn((L+T)(X(a)))$, where $\sgn 0=1$. Then $\tau=\Op(\sqrt{\dd/m})$ and
	\begin{equation}\label{eq:unif}
		8g(H)-m\le\E(A-\tau K)=2\int_{-1}^1\E\big[T(X(a))(F(a)-\sgn a)\big]\,da.
	\end{equation}
	Moreover,
	\begin{equation}\label{eq:positive}
		A,K=\Op\left(\max\{m-8g(H),0\}+\sqrt{\dd}+\frac{\dd}{m}(\dd+\wn)\right).
	\end{equation}
	For every random $a=\Op(\sqrt{\dd/m})$, we have
	\begin{align}
		Q(X(a))-\frac{L(X(a))^2}{3m}
		&=Q(\xi)-\frac{L(\xi)^2}{3m}
		+\op(\dd+\wn),\label{eq:freeze}\\
		T(X(a))
		&=T(\xi)+\op(\sqrt m)
		+\Op\left(\sqrt{\tfrac{\dd}{m}}
		(\dd+\wn)\right).\label{eq:freezeT}
	\end{align}
	Both estimates also hold with $X(a-)$ in place of $X(a)$.
\end{lemma}
\begin{proof}[\bf Proof]
	Taking $x=0$ in \eqref{eq:diff}, we have $\lambda=z_i=a$ and $G=4T(X(a))$. The identity holds for $|a|<1$ and extends to $[-1,1]$ by continuity. Conditional on $U_i=a$, the vertex $i$ is the vertex $p$ if and only if $P_i=1$, almost surely. Hence
	\[
	\E(A-\tau K)=\frac12\int_{-1}^1\sum_i\E[P_i(A_i-aK_i)]\,da.
	\]
	Since $R(X(\pm1))=-m$, $F(\pm1)=\pm1$ and $\E T(X(a))=ma^3$, integrating \eqref{eq:diff} gives
	\[
		\E(A-\tau K)=-m+2\int_{-1}^1\E[T(X(a))F(a)]\,da=2\int_{-1}^1\E[T(X(a))(F(a)-\sgn a)]\,da.
	\]
	Together with \eqref{eq:adjacent-score}, this proves \eqref{eq:unif}. Since $\E[(L+T)(X(a))]=m(3a+a^3)$, the argument for \eqref{eq:tail} gives $\PP(F(a)\ne\sgn a) \le2\exp(-cma^2/\dd)$. As $F(a)=1$ if and only if $a\ge\tau$, we have $\tau=\Op(\sqrt{\dd/m})$. For fixed $a$, put $z=X(a)-a\one$. Expanding over the edges of $H$, we obtain
	\begin{equation}\label{eq:expansion-T}
		T(X(a))=T(z)+aQ(z)+a^2L(z)+ma^3.
	\end{equation}
	Since the $z_i$ are independent with mean zero and variance at most one, orthogonality gives
	\begin{equation}\label{eq:Tnorm}
		\|T(X(a))\|_2\le\sqrt m+|a|\wn+a^2\dn+m|a|^3.
	\end{equation}
	By \eqref{eq:unif} and Cauchy--Schwarz,
	\[
		|\E(A-\tau K)|\le O(1)\int_{-1}^1\big(\sqrt m+|a|\wn+a^2\dn+m|a|^3\big)e^{-cma^2/\dd}\,da=O\left(\sqrt{\dd}+\frac{\dd}{m}(\dd+\wn)\right),
	\]
	where we used $\dn^2=3m\dd$. By \eqref{eq:adjacent-score}, $|K|\le A+\max\{m-8g(H),0\}$. Thus 
	\[
	(1-|\tau|)\big(A+\max\{m-8g(H),0\}\big)\le A-\tau K+\max\{m-8g(H),0\}.
	\]
	Since $\tau=\op(1)$, Markov's inequality gives \eqref{eq:positive}.
	
	It remains to prove \eqref{eq:freeze} and \eqref{eq:freezeT}. Let $R$ be a homogeneous multilinear polynomial of fixed degree $k$ and put $v=\|R(\xi)\|_2$. As the vertices are revealed in increasing order of $U_i$, the process ${R(X(a)-a\one)}/{(1-a)^k}$ for $-1<a<1$, is a martingale. Indeed, for $a<b<1$, each vertex with $U_i>a$ satisfies $\PP(U_i\le b\mid U_i>a)={(b-a)}/{(1-a)}$. Hence each $(X_i(a)-a)/(1-a)$ is a martingale, and the assertion follows by independence and multilinearity. By orthogonality,
	\[
	\E\left(\frac{R(X(a)-a\one)}{(1-a)^k}\right)^2=v^2\left(\frac{1+a}{1-a}\right)^k.
	\]
	Choose $\sqrt{\dd/m}\ll\varepsilon\ll1$. Applying Doob's $L^2$ inequality to the increments from $-\varepsilon$, we obtain $	\E\sup_{|a|\le\varepsilon} |R(X(a)-a\one)-R(\xi)|^2 =O(\varepsilon v^2)$. Consequently, for every random $a=\Op(\sqrt{\dd/m})$, we obtain $R(X(a)-a\one)=R(\xi)+\op(v)$. The same holds for $X(a-)$. Applying this estimate to $L,Q,T$, whose $L^2$ norms at $\xi$ are $\dn,\wn,\sqrt m$, respectively, and using
	\[
	Q(X(a))-\frac{L(X(a))^2}{3m}=Q(z)-\frac{L(z)^2}{3m},
	\]
	we obtain \eqref{eq:freeze}. Finally, \eqref{eq:freezeT} follows from \eqref{eq:expansion-T} and $\dn^2=3m\dd$.
\end{proof}

\subsection{Degree and codegree structure}\label{subsec:Degree and codegree structure}
\begin{lemma}\label{lem:cluster}
Suppose that $\sqrt m+\max\{m/8-g(H),0\}=o(\dd+\wn)$. Then $\wn=O(\dd)$ and there is a set $C\subseteq V(H)$ with $|C|\sim3m/\dd$ and $e(C)=m-o(m)$ such that $d_i=(1+o(1))\dd$ uniformly for $i\in C$. Furthermore,
\begin{equation}\label{eq:core}
 \sum_{i<j}\left(w_{ij}-\frac{2d_id_j}{3m}\right)^2=o(\dd^2),\qquad L(X^\pm)=\pm\dd+\op(\dd).
\end{equation}
In particular $\dd=O(m^{2/3})$.
\end{lemma}
\begin{proof}[\bf Proof]
Put $r=\dd+\wn$. By Lemma~\ref{lem:freeze}, $A,K,T(X^\pm)=o_P(r)$ and $Q(\xi)-L(\xi)^2/(3m)=O_P(r)$. Consequently, $|(L+T)(X^\pm)|+{L(X^\pm)^2}/{(3m)}=O_P(r)$. Since $r=o(m)$, we obtain $L(X^\pm)=O_P(r)$ and $L(X^\pm)^2/(3m)=o_P(r)$. Using $(L+T)(X^-)<0\le (L+T)(X^+)$ and $L(X^+)-L(X^-)=2d_p$, we have
\begin{equation}\label{eq:adjacent}
		Q(X^\pm)=-d_p+o_P(r),\qquad L(X^\pm)=\pm d_p+o_P(r),\qquad d_p=\frac{L(\xi)^2}{3m}-Q(\xi)+o_P(r).
\end{equation}
We first establish the following estimate:
\begin{equation}\label{eq:cheap}
	\sum_i\bigl(|\partial_iQ(X^\pm)|+|\partial_iT(X^\pm)|\bigr)=o_P(m).
\end{equation}
Let $y_i=-\sgn(\partial_iQ(\xi))$ and $b=\sqrt{\delta/(3m)}$. By expansion and \eqref{eq:score},
\[
-4\delta\le\mathbb E Q((1-b)\xi+by)\le -b(1-b)\sum_i\mathbb E|\partial_iQ(\xi)|+3mb^2.
\]
Thus $\sum_i\mathbb E|\partial_iQ(\xi)|=O(\sqrt{m\delta})=o(m)$. Moreover, by Lemma~\ref{lem:moment},
\[
\mathbb E|\partial_iT(\xi)|\le\sqrt{d_i}\le\left(\sum_jw_{ij}^2\right)^{1/2}\le 3\mathbb E|\partial_iQ(\xi)|.
\]
Reversing the sign of vertex $j$ changes the sum in \eqref{eq:cheap} by at most $8d_j$. Choose $\varepsilon=o(1)$ such that $\mathbb P(|\tau|\le\varepsilon)=1-o(1)$. Since the expected total degree of vertices with $|U_j|\le\varepsilon$ is $3m\varepsilon$, Markov's inequality gives \eqref{eq:cheap}.
\begin{claim}\label{claim:p>o1}
For every fixed $t,\alpha>0$, 
\begin{equation}\label{eq:light}
	\sum_{d_i\le t\dd}d_i=\Omega(m)
	\quad\Longrightarrow\quad
	\mathbb P(d_p\ge t\dd+\alpha r)=o(1).
\end{equation}
\end{claim}
\begin{proof}
Suppose otherwise. Passing to a subsequence, we may choose orders for which $d_p\ge t\dd+\alpha r$, and the estimates \eqref{eq:adjacent}, \eqref{eq:cheap} and $T(X^\pm)=o_P(r)$ hold with deterministic $o(r)$ and $o(m)$ errors.

The vertices of degree at most $t\dd$ have the same signs in $X^-$ and $X^+$, since none of them is $p$. As $L(X^\pm)=\pm d_p+o(r)$, the two values have opposite signs. Hence one of the two parts contains at least half the total degree of these vertices in vertices whose signs agree with $\sgn L$. Move these vertices to the other part until their total degree $z$ first reaches $\alpha r/4$. At each step choose a vertex of positive degree minimizing ${(|\partial_iQ|+|\partial_iT|)}/{d_i}$. This minimum is $o(1)$ throughout, since the available vertices have total degree $\Omega(m)$, whereas the sum in \eqref{eq:cheap} increases by at most $8z=O(r)=o(m)$. Thus the total changes in $Q$ and $T$ are $o(r)$.  Now
\[
\frac{\alpha r}{4}\le z\le t\dd+\frac{\alpha r}{4}\le d_p-\frac{3\alpha r}{4}.
\]
Consequently, the new partition satisfies
\[
Q+|L+T|\le -d_p+|d_p-2z|+o(r)\le -\frac{\alpha r}{2}+o(r),
\]
contrary to \eqref{eq:score}. This proves the claim.
\end{proof}
\begin{claim}\label{claim:dp}
We have $\wn=O(\dd)$, $d_p=\dd+o_P(\dd)$ and 
\[
\sum_{i<j}\left(w_{ij}-\frac{2d_id_j}{3m}\right)^2=o(\dd^2).
\]
\end{claim}
\begin{proof}
For $t>1$, the Cauchy--Schwarz inequality and $\sum_i d_i^2=3m\dd$ give
\[
\sum_{d_i\le t\dd}d_i\ge 3m-\frac{1}{t\dd}\sum_i d_i^2=3m(1-1/t).
\]
Claim \ref{claim:p>o1}, by taking $t\downarrow1$ and then $\alpha\downarrow0$, gives $(d_p-\dd)_+=o_P(r)$. Put
\[
P=Q(\xi)-\frac{L(\xi)^2}{3m}+\dd=\sum_{i<j}\left(w_{ij}-\frac{2d_id_j}{3m}\right)\xi_i\xi_j.
\]
By \eqref{eq:adjacent}, $(-P)_+=o_P(r)$, while $\|P\|_2\le\wn+\sqrt2\,\dd=O(r)$. Splitting the expectation according to whether $(-P)_+$ exceeds a fixed positive multiple of $r$, and applying Cauchy--Schwarz, gives $\mathbb E(-P)_+=o(r)$. Since $\mathbb EP=0$, $\mathbb E|P|=2\mathbb E(-P)_+=o(r)$. Lemma~\ref{lem:moment} therefore gives $\|P\|_2=o(r)$. It follows that $\wn\le\|P\|_2+\sqrt2\,\dd=o(\dd+\wn)+\sqrt2\,\dd$, and hence $r=O(\dd)$. Orthogonality now gives
\[
\sum_{i<j}\left(w_{ij}-\frac{2d_id_j}{3m}\right)^2=\|P\|_2^2=o(\dd^2).
\]
Finally, \eqref{eq:adjacent} gives $d_p=\dd+o_P(\dd)$.
\end{proof}
It remains to obtain the asserted set $C$. For every fixed $0<t<1$, Claim \ref{claim:p>o1} implies $\sum_{d_i\le t\dd}d_i=o(m)$; otherwise, a sufficiently small fixed $\alpha$ would contradict $d_p/\dd\to1$ in probability. For fixed $0<\varepsilon<1$, we consequently have
\[
	\sum_i d_i(\dd-d_i)_+\le \dd\sum_{d_i\le(1-\varepsilon)\dd}d_i+\varepsilon\dd\sum_i d_i=o(m\dd)+3\varepsilon m\dd.
\]
Letting $\varepsilon\downarrow0$ gives
\[
\sum_i d_i|d_i-\dd|=2\sum_i d_i(\dd-d_i)_+=o(m\dd),
\]
where we used $\sum_i d_i(d_i-\dd)=0$. Choose $\varepsilon=o(1)$ sufficiently slowly and put $C=\{i:|d_i-\dd|\le\varepsilon\dd\}$. Then
\[
\sum_{i\notin C}d_i\le\frac{1}{\varepsilon\dd}\sum_i d_i|d_i-\dd|=o(m).
\]
Thus $e(C)=m-o(m)$ and $|C|\sim3m/\dd$. Finally, $e(C)\le\binom{|C|}{3}$ gives $\dd=O(m^{2/3})$.
\end{proof}

Call a pair \emph{eligible} if its two priorities lie in $[-1,-1/2]$ and $[1/2,1]$, respectively. Given a matching $\mathcal M$ chosen independently of the priorities, independently exchange the priorities of each eligible pair with probability $1/2$, and let $X'$ denote the resulting process. By symmetry, $X'$ has the same distribution as $X$. For $|a|<1/2$, such an exchange changes $L(X(a))$ by $2(d_i-d_j)$ or $-2(d_i-d_j)$, each with probability $1/32$, and otherwise leaves it unchanged. Conditional on $\mathcal M$, these contributions are independent. Hence
\begin{equation}\label{eq:swapvar}
	\E[Z\mid\mathcal M]=0,\qquad
	\E[Z^2\mid\mathcal M]
	=\frac14\sum_{{i,j}\in\mathcal M}(d_i-d_j)^2.
\end{equation}

\begin{lemma}\label{lem:matching}
Under the assumptions of Lemma~\ref{lem:cluster}, let $C$ be the set obtained there.
Every matching $\mathcal M$ of pairs in $C$ satisfies
\begin{equation}\label{eq:match}
 \sum_{\{i,j\}\in\mathcal M}(d_i-d_j)^2=o(\dd^2).
\end{equation}
If the matching is chosen independently of the priorities, then with
probability $1-o(1)$ the first move making $L+T$ nonnegative is the
same in both orders.
\end{lemma}
\begin{proof}[\bf Proof]
By Claim \ref{claim:dp} and the monotonicity of $L$, the unique crossing of zero occurs at $p$, with probability $1-o(1)$. Hence
\begin{equation}\label{eq:min-L}
	\min_{-1\le a\le1}|L(X(a))|=\dd+\op(\dd).
\end{equation}
Suppose that \eqref{eq:match} fails. Since $\max_{i\in C}|d_i-\dd|=o(\dd)$, every summand is $o(\dd^2)$ uniformly. Passing to a subsequence, we may therefore choose a deterministic submatching whose sum is $(c+o(1))\dd^2$ for some fixed $0<c<1/8$. Exchange only these pairs. By \eqref{eq:swapvar}, we obtain $\E Z^2=(c/4+o(1))\dd^2$ and $\E Z^4\le16(\E Z^2)^2$. Applying $u^2\le  c/8+\one_{\{\sqrt{c/8}\le |u|\le1\}}+u^4$
to $u=Z/\dd$, we obtain $\PP\bigl(\sqrt{c/8}\,\dd\le |Z|\le\dd\bigr)\ge c/8-c^2+o(1)$. Since $\tau=\op(1)$, on this event, with probability $1-o(1)$, one of $L(X^\pm)+Z$ has absolute value at most $(1-\sqrt{c/8}/2)\dd$. This contradicts \eqref{eq:min-L}, since the exchanged process has the same distribution as the original one. Thus \eqref{eq:match} holds.

The estimate is uniform over all matchings, since the argument applies to a matching maximizing the left-hand side of \eqref{eq:match}. By \eqref{eq:swapvar}, we consequently have $Z=\op(\dd)$ for every matching chosen independently of the priorities. As $\tau=\op(1)$, the exchange does not affect the move at $\tau$ with probability $1-o(1)$. Moreover, by \eqref{eq:core}, this move still takes $L$ strictly across zero. The same holds for the exchanged order, by equality in distribution. Since $L$ is nondecreasing, there is at most one such strict crossing. Hence the first move making $L+T$ nonnegative is the same in both orders, as required.
\end{proof}

\section{Exchanging vertices in pairs}\label{sec:Exchanging vertices in pairs}
In this section, we study the changes in the internal edge counts when pairs of vertices are exchanged between the two parts. Using multilinear polynomials and random matchings, we obtain an upper bound on $g(H)$ and establish several lemmas for the proof of Theorem~\ref{thm:scott}.

Condition on the original priorities and the matching. The two orientations of each eligible pair are then independent and equally likely. For $|a|<1/2$, the two vertices in each such pair have opposite signs. Consequently, $Q(X'(a))$ has degree at most two in the orientation variables, while the cubic part of $T(X'(a))$ does not depend on $a$. Throughout this section, we use $s_i^2=1$ to write all polynomials in the orientation variables as multilinear polynomials.
\subsection{Multilinear polynomials}\label{subsec:Multilinear polynomials}
\begin{lemma}\label{lem:parts}
Let $s_1,\ldots,s_n$ be independent uniform random signs, and let $R$ be a homogeneous multilinear polynomial of degree $k\ge1$. Suppose that $\max_i\|\partial_iR\|_2=o(1)$. Let $Y=(Y_1,\ldots,Y_\ell)$, where $\ell$ is fixed, and each $Y_j$ is a multilinear polynomial of bounded degree with $\|Y_j\|_2=O(1)$. Then, for every bounded $C^2$ function $\psi$ with bounded first and second derivatives,
\begin{equation}\label{eq:parts}
	k\mathbb E[R\psi(Y)]=\sum_j\mathbb E\big[\psi_j(Y)\langle\nabla R,\nabla Y_j\rangle\big]+o(1).
\end{equation}
For fixed $R$ and $Y$, the error is uniform over functions $\psi$ with a common bound on their second derivatives.
\end{lemma}
\begin{proof}[\bf Proof]
By orthogonality, $\sum_i\E[\partial_i R\,\partial_i(\psi(Y))]=
k\E[R\psi(Y)]$, since each monomial of $R$ is counted $k$ times.
Taylor's formula gives
\[
 \partial_i(\psi(Y))=\sum_j\psi_j(Y)\partial_iY_j
       +O\left(\sum_j(\partial_iY_j)^2\right).
\]
By Cauchy--Schwarz and Lemma~\ref{lem:moment}, the total error is
$O(\max_i\|\partial_iR\|_2\sum_{i,j}\|\partial_iY_j\|_2^2)=o(1)$,
as $\sum_i\|\partial_iY_j\|_2^2\le(\deg Y_j)\|Y_j\|_2^2$.
\end{proof}

\begin{lemma}\label{lem:small}
Suppose that $\dd+\wn=O(\sqrt m)$. Then, for every fixed $\varepsilon>0$,
\[
 \liminf_{m\to\infty}\PP\left(Q(\xi)<(-1/2+\varepsilon)\sqrt{6m}\right)>0 .
\]
\end{lemma}
\begin{proof}[\bf Proof]
We first show that for a real symmetric matrix $A$ with zero diagonal,
$\|A\|_{\Frob}^2=\sum_{i,j}a_{ij}^2=1$ and for each $\gamma>0$
$\max_i\sum_j a_{ij}^2=o(1)$,
\begin{equation}\label{eq:negative}
 \liminf\PP(\xi^\top A\xi<-1+\gamma)>0.
\end{equation}
Put $X=\xi^\top A\xi$ and $Z=\xi^\top A^2\xi$. Then $\E X^2=2$, $\E Z=1$ and $\E Z^2\le3$. Moreover,
\[
 \|\nabla X\|^2=4Z,\qquad
 \langle\nabla X,\nabla Z\rangle
 =4\xi^\top A^3\xi-4\sum_i(A^2)_{ii}\xi_i(A\xi)_i .
\]
The last sum is $o(1)$ in $L^1$, since $\sum_i(A^2)_{ii}^2\le\max_i(A^2)_{ii}=o(1)$ and $\E Z=1$. Also $\xi^\top A^3\xi\le Z$, as $\|A\|_{\mathrm{op}}\le1$.

Suppose that \eqref{eq:negative} fails. Passing to a subsequence, we may assume that $\PP(X<-1+\gamma)=o(1)$ for some $0<\gamma<1$. Fix $t>0$ and choose a nonnegative bounded smooth function $\psi$ with bounded derivatives that equals $e^{-tx}$ on $[-1,\infty)$. Applying Lemma~\ref{lem:parts} with $Y=X$ and $R=X,Z-1$, respectively, gives $\E[X\psi(X)]=-2t\E[Z\psi(X)]+o(1)$ and $\E[(Z-1)\psi(X)]\ge -2t\E[Z\psi(X)]+o(1)$. Here we used $\psi'=-t\psi$ on $[-1,\infty)$; the contribution from its complement is $o(1)$ by the moment bounds above. Consequently,
\[
(-1+\gamma)\E\psi(X)-o(1)\le \E[X\psi(X)]\le -\frac{2t}{1+2t}\E\psi(X)+o(1).
\]
For each fixed $t$, $\E\psi(X)$ is bounded away from zero:
indeed, $\PP(-1\le X\le3)\ge1-2/9-o(1)$.
Taking $t$ sufficiently large gives a contradiction.
This proves \eqref{eq:negative}.

We now apply \eqref{eq:negative} to the codegrees. Let $A=(a_{ij})$ be the matrix with $a_{ij}=w_{ij}/(2\sqrt{6m})$ for $i\ne j$ and $a_{ii}=0$.
Delete every row whose squared norm exceeds $m^{-1/6}$, together with the corresponding column, and let $B$ be the set of remaining vertices. Since $\|A\|_{\Frob}^2=O(1)$, the number of deleted vertices is $O(m^{1/6})$. By Cauchy--Schwarz, their total degree is at most $O(m^{1/12}\|d\|_2)=o(m)$, where $\|d\|_2^2=3m\dd=O(m^{3/2})$. Thus $e(B)=m-o(m)$. Since $w_{ij}^2\ge w_{ij}$, the restriction $A_B$ of $A$ to $B$ satisfies $\|A_B\|_{\Frob}^2\ge{6e(B)}/{(24m)}=1/4-o(1)$. Its maximum squared row norm is $o(1)$. Normalize $A_B$ and apply \eqref{eq:negative}. For every fixed $0<\varepsilon<1/2$, this gives
\[
\PP\left(
\sum_{\substack{i<j\\i,j\in B}}w_{ij}\xi_i\xi_j
<(-1/2+\varepsilon)\sqrt{6m}
\right)\ge c_\varepsilon
\]
for some constant $c_\varepsilon>0$.

Finally, condition on the signs in $B$. The remaining terms form a centered multilinear polynomial $P$ of degree at most two in the other signs. If $P\ne0$, Lemma~\ref{lem:moment} and Cauchy--Schwarz give
\[
\frac{\|P\|_2}{9}\le \mathbb E|P|=2\mathbb E(-P)_+\le 2\|P\|_2\mathbb P(P\le0)^{1/2}.
\]
Hence $\PP(P\le0)\ge1/324$. The same conclusion is immediate if $P=0$. Thus, with probability at least $c_\varepsilon/324$, the omitted terms are nonpositive while the sum over $B$ is below the required threshold. This proves the lemma.
\end{proof}
\begin{lemma}\label{lem:shift}
	Condition on data $\mathcal D$, and let $s_i$ be independent uniform random signs. Let $U$ and $V$ be multilinear polynomials of degrees at most two and three, respectively, whose coefficients are determined by $\mathcal D$. Suppose that $U,V=O_P(1)$. Write $F=\sum_{i<j<k}c_{ijk}s_is_js_k$ for the cubic part of $V$, extend $c_{ijk}$ symmetrically and set it to zero on repeated indices. Let $C_{i,\{j,k\}}=c_{ijk}$ for $j<k$. Suppose that, for some fixed $v>0$,
	\begin{equation}\label{eq:cubic-condition}
		\sum_{i<j<k}c_{ijk}^2=v+o_P(1),\qquad \|CC^\top\|_{\Frob}=o_P(1).
	\end{equation}
	If $\liminf\PP(U\in J)>0$ for a compact interval $J$, then, for every open interval $I\supset J$ and every nonempty open interval $I'$, $\liminf\PP(U\in I,\ V\in I')>0$.
\end{lemma}
\begin{proof}[\bf Proof]
Suppose otherwise. Passing to a subsequence, we may assume that $\PP(U\in J)\ge2\alpha>0$ and $\PP(U\in I,V\in I')\to0$. By \eqref{eq:cond}, the conditional second moments of $U,V$ are bounded in probability. Thus, after choosing a fixed bound and passing to a further subsequence, we may fix data for which \eqref{eq:cubic-condition} holds, $\mathbb E(U^2+V^2)=O(1)$, $\PP(U\in J)\ge\alpha$ and $\PP(U\in I,V\in I')=o(1)$. All probabilities and expectations below are conditional on these fixed data. We first record a consequence of \eqref{eq:cubic-condition}. Since $\|C\|_{\mathrm{op}}^2\le\|CC^\top\|_{\Frob}=o(1)$ and $\|C^\top C\|_{\Frob}=\|CC^\top\|_{\Frob}$, we have $\max_i\|\partial_iF\|_2=o(1)$.
\begin{claim}\label{cl:gradient}
	For every multilinear polynomial $R$ of degree at most two with $\|R\|_2=O(1)$, we have
	\begin{equation}\label{eq:gradient}
		\|\nabla F\|^2=3v+o(1),\qquad\langle\nabla F,\nabla R\rangle=o(1),
	\end{equation}
	where both estimates hold in $L^2$.
\end{claim}
\begin{proof}
Since $\partial_iF=\sum_{j<k}c_{ijk}s_js_k$, the constant term of $\|\nabla F\|^2$ is $3\sum_{i<j<k}c_{ijk}^2$, and the coefficient of $s_js_k$
is $4(CC^\top)_{jk}$. Each quartic coefficient is a sum of at most six entries of $C^\top C$. Hence $\mathbb E\left|\|\nabla F\|^2-3v\right|^2\le16\|CC^\top\|_{\Frob}^2+6\|C^\top C\|_{\Frob}^2+o(1)=o(1)$. Write
\[
R=a+\sum_i b_i s_i+\sum_{i<j}P_{ij}s_is_j,
\]
where $P$ is symmetric with zero diagonal. By orthogonality, $\|b\|_2+\|P\|_{\Frob}=O(1)$. The linear, quadratic and cubic coefficient vectors of $\langle\nabla F,\nabla R\rangle$ are bounded, respectively, by $2\|C\|_{\mathrm{op}}\|P\|_{\Frob}$, $\|C\|_{\mathrm{op}}\|b\|_2$ and $3\|C^\top\|_{\mathrm{op}}\|P\|_{\Frob}$. All three are $o(1)$. Orthogonality proves the claim.
\end{proof}
Choose $K$ sufficiently large that $\PP(U\in J,\ |F|\le K,\ |V|\le K)\ge\alpha/2$. Take a closed interval $J'\subset I'$ of positive length, and choose finitely many real numbers $t_1,\ldots,t_q$ such that the intervals $J'-t_j$ cover $[-K,K]$. Let $B>\max_j|t_j|$, and choose a smooth function $0\le\phi\le1$ with compact support in $\mathbb R\times I\times I'$ that equals one on $[-K-B,K+B]\times J\times J'$. For $|t|\le B$, put $h(t)=\mathbb E\phi(F+t,U,V+t)$.

Apply Lemma~\ref{lem:parts} with $R=F$ and $Y=(F,U,V)$, using Claim~\ref{cl:gradient}. Since $\langle\nabla F,\nabla U\rangle=o(1)$ and $\langle\nabla F,\nabla V\rangle=3v+o(1)$, we obtain, uniformly for $|t|\le B$, 
\[
3\mathbb E[F\phi(F+t,U,V+t)]
=3v\mathbb E[(\phi_1+\phi_3)(F+t,U,V+t)]+o(1).
\]
Consequently, $\mathbb E[F\phi(F+t,U,V+t)]=vh'(t)+o(1)$. On the support of $\phi(F+t,U,V+t)$, the variable $F$ is bounded by a constant depending only on $B$ and the support of $\phi$. Hence $|h'(t)|\le C h(t)+o(1)$ for some fixed constant $C$. Integrating in both directions from zero gives $\sup_{|t|\le B}h(t)\le e^{CB}\bigl(h(0)+o(1)\bigr)=o(1)$, since $h(0)\le\PP(U\in I,V\in I')=o(1)$.

On the other hand, whenever $U\in J$, $|F|\le K$ and $|V|\le K$, some $t_j$ satisfies $V+t_j\in J'$. By the choice of $\phi$,
\[
\sum_{j=1}^q h(t_j)\ge\PP(U\in J,\ |F|\le K,\ |V|\le K)\ge\alpha/2,
\]
a contradiction. This proves the lemma.
\end{proof}

\subsection{Random matchings}\label{subsec:Random matchings}
Choose uniform perfect matchings independently on several disjoint vertex sets of even order, each of size at least $b$. Assume that these matchings are independent of the priorities. Exchange eligible pairs as in Lemma~\ref{lem:matching}. In applying Lemma~\ref{lem:shift}, we take the original priorities and the matchings as fixed data.
\begin{lemma}\label{lem:pairs}
Suppose that the matched vertex sets have size at least $b$, their union $B$ spans $m-o(m)$ edges, and $\wn^2=o(bm)$, $\wn^2\max_{i\in B}d_i=o(m^2)$. Then the cubic part of $T(X'(0))/\sqrt{6m}$, as a polynomial in the orientations of the eligible pairs, satisfies \eqref{eq:cubic-condition} with $v=1/(6\cdot8^3)$.
\end{lemma}
\begin{proof}[\bf Proof]
Put $d_*=\max_{i\in B}d_i$. Since $\wn^2\ge3m$, the assumptions give $b\to\infty$ and $d_*=o(m)$. First assign opposite signs to the vertices of each matched pair. Every edge in $B$ then contributes a cubic monomial, unless it contains a matched pair. The expected number of such exceptions is at most $3m/(b-1)=o(m)$.

We next bound the number of pairs of distinct edges producing the same monomial. Fix an ordering $xyz$ of each edge and one of the seven nonempty replacement patterns, relabelling vertices so that $x$ is replaced by its partner. Expose the partners of $y,z$, and denote the vertices prescribed by the pattern by $y',z'$. We may ignore edges whose vertices do not belong to distinct matched pairs. The conditional
probability that the partner of $x$ completes an edge with $y',z'$ is at most $w_{y'z'}/(b-5)$. For each resulting matching, the maps $y\mapsto y'$ and $z\mapsto z'$ are each either the identity or the partner permutation. Hence, by Cauchy--Schwarz,
\[
\sum_{y,z\in B}w_{yz}w_{y'z'}\le \sum_{y,z\in B}w_{yz}^2\le 2\wn^2.
\]
Summing over the seven patterns, the expected number of such pairs of edges is $O(\wn^2/b)=o(m)$.

It follows that, before restricting to eligible pairs, the sum of the squared cubic coefficients is $m+o_P(m)$: each edge contributes one monomial, while the exceptional edges and collisions account for only $o_P(m)$ terms.

Conditional on the matching, each pair is eligible with probability $1/8$, independently of the others. Thus the conditional expectation of the sum of squared coefficients after restricting to eligible pairs is $8^{-3}$ times its value before restriction. Each coefficient has absolute
value at most eight, and each monomial shares a pair with at most $6d_*$ other monomials. Consequently, the conditional variance is $O(md_*)=o(m^2)$. By Chebyshev's inequality, the sum of squared coefficients after restriction is $(8^{-3}+o_P(1))m$. After division by $6m$, this gives $\sum_{i<j<k}c_{ijk}^2=\frac{1}{6\cdot8^3}+o_P(1)$.

It remains to bound $\|CC^\top\|_{\Frob}$. For a column indexed by two matched pairs $\{I,J\}$, its absolute sum is at most $\sum_{i\in I,\ j\in J}w_{ij}/{\sqrt{6m}}$. By Cauchy--Schwarz, the sum of the squares of these column bounds is at most $4\wn^2/(6m)$. Moreover, every row has absolute sum at most $2d_*/\sqrt{6m}$, and every entry has absolute value at most $8/\sqrt{6m}$. Therefore,
\[
	\|CC^\top\|_{\Frob}^2\le \max_{i,j}|(CC^\top)_{ij}|\sum_{i,j}|(CC^\top)_{ij}|\le\frac{16d_*}{6m}\cdot\frac{4\wn^2}{6m}=o(1),
\]
by the assumed bound on $\wn^2d_*$. This proves \eqref{eq:cubic-condition}.
\end{proof}

\begin{proposition}\label{prop:subcritical}
If $\dd+\wn=O(\sqrt m)$, then
$g(H)\le m/8-(\sqrt6/16-o(1))\sqrt m$.
\end{proposition}
\begin{proof}[\bf Proof]
Suppose otherwise. Passing to a subsequence, we may assume that $8g(H)-m\ge(-1/2+3\varepsilon)\sqrt{6m}$ for some fixed $0<\varepsilon<1/6$. We construct a matching to which Lemma~\ref{lem:pairs} applies. First omit vertices with $d_i>\sqrt m\log m$. Their total degree is at most ${\sum_i d_i^2}/{(\sqrt m\log m)}=O(m/\log m)=o(m)$. Partition the remaining vertices according to the intervals $[j/\log m,(j+1)/\log m)$ containing $\sqrt{d_i}$. Omit groups of size less than $\log m+1$, and remove one vertex from each remaining odd group. Since there are $O(m^{1/4}\log^{3/2}m)$ groups and each vertex has degree at most $\sqrt m\log m$, the additional total degree removed is $o(m).$ The remaining groups have even order at least $\log m$. Choose a uniform perfect matching in each group, independently. Its union $\mathcal M$ covers a set $B$ spanning $m-o(m)$ edges, and
\[
\sum_{\{i,j\}\in\mathcal M}(d_i-d_j)^2\le \frac{2}{\log^2m}\sum_{\{i,j\}\in\mathcal M}(d_i+d_j)\le \frac{6m}{\log^2m}.
\]
Moreover, $\wn^2=O(m)$ and $\max_{i\in B}d_i\le\sqrt m\log m$. Thus Lemma~\ref{lem:pairs} applies with $b=\log m$.

At the original move, \eqref{eq:positive} and \eqref{eq:freeze} give $Q(X^+)+|(L+T)(X^+)|=O_P(\sqrt m)$. Since $Q(\xi)-L(\xi)^2/(3m)=O_P(\sqrt m)$, we obtain $(L+T)(X^+)=O_P(\sqrt m)$. By \eqref{eq:freezeT}, we also have $L(X^+)=O_P(\sqrt m)$. Let $Z=L(X'(0))-L(X(0))$. By \eqref{eq:swapvar} and the construction of $M$, we have $\mathbb EZ^2\le 3m/(2\log^2m)=o(m)$, and hence $Z=o_P(\sqrt m)$. Since $\tau=o_P(1)$, with probability $1-o(1)$ we have $|\tau|<1/2$. On this event, the definition of eligible pairs gives $L(X'(\tau))-L(X(\tau))=Z$. Consequently, $L(X'(\tau))=L(X^+)+o_P(\sqrt m)=O_P(\sqrt m)$. Evaluate the new order at time $\tau$, and put $U={Q(X'(\tau))}/{\sqrt{6m}}$, $V={(L+T)(X'(\tau))}/{\sqrt{6m}}$. By the uniform estimates in Lemma~\ref{lem:freeze}, $V=O_P(1)$ and
\[
U=\frac{Q(X'(0))-L(X'(0))^2/(3m)}{\sqrt{6m}}+o_P(1)=O_P(1).
\]
Since $X'(0)$ has the same distribution as $\xi$, Lemma~\ref{lem:small}, applied with $\varepsilon/3$, and the boundedness of $U$ give a compact interval $J\subset(-\infty,-1/2+\varepsilon)$ such that $\liminf\mathbb P(U\in J)>0$. Conditional on the original priorities and the matching, $U,V$ are multilinear polynomials of degrees at most two and three, respectively. By Lemma~\ref{lem:pairs}, their cubic coefficients satisfy \eqref{eq:cubic-condition} with probability $1-o(1)$. Hence Lemma~\ref{lem:shift}, applied with an open interval $I$ containing $J$ and
contained in $(-\infty,-1/2+\varepsilon)$, and with $I'=(-\varepsilon,\varepsilon)$, gives $\liminf\PP\bigl(U<-1/2+\varepsilon,\ |V|<\varepsilon\bigr)>0$. This contradicts $U+|V|\ge-1/2+3\varepsilon$, which follows from \eqref{eq:score}. The proposition follows.
\end{proof}

\section{Proof of Theorem~\ref{thm:scott} and sharpness}\label{sec:proof of theorem}
In this section, we complete the proof of Theorem~\ref{thm:scott} and derive Theorem~\ref{thm:sharp}. We also give three constructions showing that the bounds in the first three cases of Theorem~\ref{thm:scott} are asymptotically tight. Lemma~\ref{prop:linear} proves the fourth bound. In the next three subsections $\delta=o(m)$. We first record the common argument for the first and second ranges.

Suppose the hypotheses of Lemma~\ref{lem:cluster} hold. Pair the vertices of $C$ consecutively in a uniform random permutation, independent of the priorities, leaving the last vertex unpaired if $|C|$ is odd. Exchange eligible pairs as above. At the \emph{original} move $p$ evaluate $A_p,K_p$ in the new order, writing $A',K'$ for these values. Set both to zero when $|\tau|\ge1/2$. By Lemma~\ref{lem:matching} the two orders select the same move with probability $1-o(1)$. Thus \eqref{eq:positive}, $\wn=O(\dd)$ and $\dd=O(m^{2/3})$ imply
\begin{equation}\label{eq:common}
 A',K'=\Op\big(\max\{m-8g(H),0\}+m^{1/3}\big),\qquad\PP(A'-|K'|\ge8g(H)-m)=1-o(1).
\end{equation}
Given the original priorities and the matching, $A',K'$ have degrees at most two and three in the new orientations. On $|\tau|<1/2$, $p$ belongs to no eligible pair, and the cubic part of $K'$ equals that of $T(X'(0))$. These polynomial statements do not require conditioning on agreement of the two moves.
\subsection{Proof of Theorem \ref{thm:scott}}\label{subsec:proof of 1.3}
\begin{lemma}\label{lem:first-range}
If $\delta=o(m^{2/3})$, then
$g(H)\le m/8-(\sqrt6/16-o(1))\sqrt m$.
\end{lemma}
\begin{proof}[\bf Proof]
Suppose otherwise. Passing to a subsequence, we may assume that $8g(H)-m\ge(-1/2+\varepsilon)\sqrt{6m}$ for some fixed $\varepsilon>0$. By Proposition~\ref{prop:subcritical}, $\sqrt m=o(\dd+\wn)$, since a bounded ratio $(\dd+\wn)/\sqrt m$ on any subsequence is impossible. Hence Lemma~\ref{lem:cluster} applies and we use \eqref{eq:common}. By Lemma~\ref{lem:scale}, $\dd=o(m^{2/3})$. The matched set has size $b\sim3m/\dd$, spans $m-o(m)$ edges and has maximum degree in $H$ at most $(1+o(1))\dd$. Since
\[
 \frac{\wn^2}{bm}+\frac{\wn^2\max_{i\in C}d_i}{m^2}=O(\dd^3/m^2)=o(1),
\]
Lemma~\ref{lem:pairs} applies. For odd $|C|$, condition here on the omitted vertex, as the estimates are uniform in its choice. Put $U=A'/\sqrt{6m}$ and $V=K'/\sqrt{6m}$. By \eqref{eq:common}, both are bounded in probability and $U-|V|\ge-1/2$ with probability $1-o(1)$. Take $R$ fixed so that $\PP(|U|\le R)\ge1/2$ for large $m$. As $\PP(|\tau|<1/2)\to1$, Lemma~\ref{lem:shift} applies with $J=[-R,R]$ and gives
\[
 \liminf\PP(|U|<R+1,\ V>R+2)>0 .
\]
On this event $U-|V|<-1$, a contradiction.
\end{proof}

\begin{lemma}\label{lem:third-range}
If $m^{2/3}\ll\delta\ll m$, then $g(H)\le m/8-(2/3-o(1))\delta^{3/2}/\sqrt m$.
\end{lemma}
\begin{proof}[\bf Proof]
If the assertion fails with a fixed positive deficit in the coefficient, then along the corresponding sequence $\max\{m/8-g(H),0\}=O(\delta^{3/2}/\sqrt m)=o(\delta)$. Corollary~\ref{lem:tilt} rules out $\dd=o(\delta)$ on every subsequence. Thus $\dd=\Omega(\delta)$, and Lemma~\ref{lem:cluster} gives $\dd=O(m^{2/3})$, a contradiction.
\end{proof}

\begin{lemma}\label{lem:second-range}
Let $0<c_1<c_2$ be arbitrary fixed constants. If $c_1m^{2/3}\le\delta\le c_2m^{2/3}$, then $g(H)\le m/8-(\sqrt[3]{6}/16-o(1))m^{1/3}$.
\end{lemma}
\begin{proof}[\bf Proof]
Suppose otherwise. Passing to a subsequence, we may assume that $c_1m^{2/3}\le\delta\le c_2m^{2/3}$ and $g(H)> m/8-\left({\sqrt[3]{6}}/{16}-\varepsilon\right)m^{1/3}$ for some fixed $\varepsilon>0$. Thus $\max\{m/8-g(H),0\}=O(m^{1/3})$. Since $\delta^{3/2}/\sqrt m=\Theta(\sqrt m)$, Corollary~\ref{lem:tilt} rules out $\dd=o(\delta)$ along any subsequence. Hence, by Lemma~\ref{lem:scale}, $\dd=\Theta(m^{2/3})$. Take $C$ from Lemma~\ref{lem:cluster} and put $n=|C|$. Then $n\sim {3m}/{\dd}=\Theta(m^{1/3})$, $e(C)=m-o(m)$ and $\wn=O(n^2)$. In particular, \eqref{eq:common} gives $K'=O_P(m^{1/3})=o_P(\sqrt m)$.

We first show that the cubic coefficients are negligible. Let $S_*$ be the sum of their squares in $T(X'(0))$. By \eqref{eq:cond} and orthogonality, on $|\tau|<1/2$, $S_*\le \mathbb E[(K')^2\mid\mathcal D]=o_P(m)$. Since $S_*\le8m$, it follows that
\begin{equation}\label{eq:dense-cubic}
	\mathbb E S_*=o(m).
\end{equation}
We next show that $H[C]$ is asymptotically complete. Put $\rho=6e(C)/n^3$. All pair sums below are over ordered pairs, including the diagonal. By \eqref{eq:core} and $\dd\sim3m/n$,
\[
\sum_{i,j}w_{ij}^2\le\left(\frac{2\sum_i d_i^2}{3m}+o(\dd)\right)^2=\rho^2n^4+o(n^4).
\]
Let $w^C_{ij}$ denote the codegree in $H[C]$, with $w^C_{ii}=0$. Since $w^C_{ij}\le w_{ij}$ and $\sum_{i,j\in C}w^C_{ij}=6e(C)=\rho n^3$, we obtain
\begin{equation}\label{eq:dense-pairs}
	\frac1{n^2}\sum_{i,j\in C}\left(\frac{w^C_{ij}}n-\rho\right)^2\le\frac1{n^4}\sum_{i,j}w_{ij}^2-\rho^2=o(1).
\end{equation}
Consider three matched pairs $(x_0,x_1),(y_0,y_1),(z_0,z_1)$. Their cubic coefficient, up to sign, is $\sum_{i,j,k=0}^1(-1)^{i+j+k}\one_{\{\{x_i,y_j,z_k\}\in E(H)\}}$. Choose the six vertices independently and uniformly from $C$. Each indicator has mean $\rho$, and any two distinct indicators share at most two vertices. By \eqref{eq:dense-pairs} and conditional Jensen's inequality, their conditional means differ from $\rho$ by $o(1)$ in $L^2$. Thus the product of two distinct indicators has expectation $\rho^2+o(1)$. Requiring the six vertices to be distinct changes these estimates by $O(1/n)$. Since the eight signs sum to zero, averaging the squared coefficient over the matching gives
\[
\mathbb E S_*=8^{-3}\binom{\lfloor n/2\rfloor}{3}\bigl(8\rho(1-\rho)+o(1)\bigr).
\]
Here $8^{-3}$ is the probability that all three pairs are eligible. By \eqref{eq:dense-cubic} and $\rho=\Omega(1)$, we obtain $\rho\to1$. In particular, $n\sim(6m)^{1/3}$. We now compare $H$ with a complete $3$-uniform hypergraph. Choose $C'\subseteq C$ of odd order $k\in\{n-1,n\}$, and let $H_0$ consist of all triples in $C'$, with all other vertices isolated. Use the same priorities for both hypergraphs, and attach a subscript $0$ to the corresponding quantities. Since $\rho\to1$, $|E(H)\triangle E(H_0)|=o(n^3)$. Moreover,
\begin{equation}\label{eq:dense-difference}
	\sum_i(d_i-d_{0,i})^2=o(n^5),\qquad
	\sum_{i,j}(w_{ij}-w_{0,ij})^2=o(n^4).
\end{equation}
Indeed, $\sum_i d_i^2=3m\dd\sim n^5/4$ and $\sum_{i\in C'}d_i\ge3e(C')\sim n^3/2$. Since $d_{0,i}=\binom{k-1}{2}$ on $C'$ and is zero otherwise, expansion gives the first estimate. Similarly, $\sum_{i,j}w_{ij}^2\le n^4+o(n^4)$, $\sum_{i,j\in C'}w_{ij}\ge6e(C')\sim n^3$, and $w_{0,ij}=k-2$ for distinct $i,j\in C'$, giving the second.

Fix $y\in\mathbb R$ and put $a=y/\sqrt n$. Evaluate the polynomials at $X(a)$, and write $F,F_0$ for the corresponding signs in \eqref{eq:unif}. By \eqref{eq:expansion-T}, orthogonality and \eqref{eq:dense-difference},
{\small
	\[
		\|T-T_0\|_2^2\le |E(H)\triangle E(H_0)|+a^2\sum_{i<j}(w_{ij}-w_{0,ij})^2+a^4\sum_i(d_i-d_{0,i})^2+a^6(m-m_0)^2=o(n^3),
	\]
}
and
\begin{equation*}
\|L-L_0\|_2^2\le\sum_i(d_i-d_{0,i})^2+9a^2(m-m_0)^2=o(n^5).
\end{equation*}
Let $Z=\sum_{i\in C'}X_i(a)$. Direct expansion gives $6T_0=Z^3-(3k-2)Z$ and $L_0=\binom{k-1}{2}Z$. Consequently, $|L_0+T_0|\ge c n^2|Z|$ for some absolute constant $c>0$. On $F\ne F_0$, we therefore have $|Z|\le{|(L+T)-(L_0+T_0)|}/{cn^2}$. Since $\mathbb E Z^4=O_y(n^2)$, Cauchy--Schwarz gives
\[
\mathbb E\bigl[|T_0|\one_{\{F\ne F_0\}}\bigr]\le\frac{C}{n^2}\|Z^2+n\|_2\|(L+T)-(L_0+T_0)\|_2=o(n^{3/2}).
\]
Together with $\|T-T_0\|_2=o(n^{3/2})$, this shows that the two integrands in \eqref{eq:unif} differ by $o(n^{3/2})$ at $a=y/\sqrt n$. For both hypergraphs, \eqref{eq:tail}, \eqref{eq:Tnorm} and Cauchy--Schwarz bound the absolute integrand, divided by $n^{3/2}$, by $C(1+|y|^3)e^{-cy^2}$ uniformly for $|y|\le\sqrt n$. Extending the integrands by zero outside this interval and applying dominated convergence, we obtain
\begin{equation}\label{eq:comparison}
	\mathbb E(A-\tau K)=\mathbb E(A_0-\tau_0K_0)+o(n).
\end{equation}

For $H_0$, the two parts at the selected move have sizes $(k-1)/2$ and $(k+1)/2$. Since $L_0+T_0$ has the sign of $Z$, both parts have the same larger internal edge count. Thus $K_0=0$, and $A_0=8\binom{(k+1)/2}{3}-\binom{k}{3}=-{(k-1)}/{2}$. By \eqref{eq:unif} and \eqref{eq:comparison}, $8g(H)-m\le-{(k-1)}/{2}+o(n)$. Since $k\sim n\sim(6m)^{1/3}$, this contradicts the assumed bound on $g(H)$. The lemma follows.
\end{proof}

The three lemmas above and Lemma~\ref{prop:linear} prove the bounds in Theorem~\ref{thm:scott}.

\begin{proof}[\bf Proof of Theorem~\ref{thm:sharp}]
Suppose \eqref{eq:sharp} fails for a fixed $\varepsilon>0$ along a sequence with $m\to\infty$. Pass to a subsequence on which both $\delta/m^{2/3}$ and $\delta/m$ have limits in $[0,\infty]$. If the first limit is finite and positive, Lemma~\ref{lem:second-range} gives a contradiction. If it is zero, Lemma~\ref{lem:first-range} gives $(m/8-g(H))/m^{1/3}\to\infty$. If it is infinite, the same conclusion follows from Lemma~\ref{lem:third-range} when $\delta/m\to0$, and from Lemma~\ref{prop:linear} otherwise. Each case is impossible.
\end{proof}

\subsection{Tightness of the bounds}\label{subsec:Tightness of the bounds}
We give one sequence for each of the first three ranges. This proves optimality of the constants over those ranges, without prescribing the exact excess for each $m$.

\begin{proposition}\label{prop:sharp-first}
	For every feasible pair $(m,\delta)$ with $m$ sufficiently large and $\delta=o(m^{2/3})$, we have
	\[
	\max_{\substack{|E(H)|=m\\ f(H)=3m/4+\delta}}g(H)=\frac m8-\left(\frac{\sqrt6}{16}+o(1)\right)\sqrt m.
	\]
\end{proposition}
\begin{proof}[\bf Proof]
	By Lemma~\ref{lem:first-range}, it suffices to prove the lower bound. Note that identifying one vertex from each nontrivial component of a triple system $H$ into a single vertex and deleting isolated vertices gives a connected simple triple system $H'$ with $|E(H')|=|E(H)|$, $f(H')=f(H)$ and $g(H')\ge g(H)$. Indeed, maximum cuts of the components can be chosen so that the identified vertices lie in the same part, while every bipartition of $H'$ induces a bipartition of $H$ with the same internal edge counts. Thus we may omit the connectivity requirement in the following construction. Write $\delta(F)=f(F)-3|E(F)|/4$ for the excess of a triple system $F$. A Steiner triple system $\mathcal S$ of order $r$ has $r(r-1)/6$ edges and
	\[
	L_{\mathcal S}(z)=\frac{r-1}{2}\sum_i z_i,\qquad
	Q_{\mathcal S}(z)=\frac12\left(\left(\sum_i z_i\right)^2-\sum_i z_i^2\right).
	\]
	In particular, $\delta(\mathcal S)=(r-1)/8$ by \eqref{eq:score}. We first show that for every sufficiently large $x$ we may choose $\mathcal S$ with $0\le x-r=O(\sqrt x)$ such that for all $z\in[-2,2]^r$
	\begin{equation}\label{eq:sharp-cubic}
		T_{\mathcal S}(z)=\frac1{6r}\left(\sum_i z_i\right)^3+O(r^{3/2}).
	\end{equation}
	It suffices to consider $z_i=\pm2$, since deleting terms with repeated indices from the cube costs $O(r)$ after division by $6r$ and leaves a multilinear polynomial.
	
	We need a bound for a single randomly labelled system. Let $y$ be a uniform permutation of $v\ge3$ numbers in $[-4,4]$ with sum zero, and let $P=T(y)$ for any Steiner triple system of order $v$. Write $P^{ij}$ for its value after interchanging $y_i,y_j$. Summing over the triples and using that each pair occurs once, we obtain
	\[
	\sum_{i<j}(P-P^{ij})=3(v-2)P+\sum_{i\ne j}y_i^2y_j=3(v-2)P-\sum_i y_i^3.
	\]
	Taking expectations gives $\E P=O(1)$. Since each link is a matching and $\E y_i y_j=O(1/v)$ for $i\ne j$, the link sum $\partial_iT(y)$
	has mean $O(1)$ and changes by $O(1)$ under a transposition. Reveal the entries in turn. Two choices for the next entry can be coupled by a single transposition, so Azuma's inequality gives $\|\partial_iT(y)\|_{2k}=O(\sqrt{kv})$ for every integer $k\ge1$. The same bound holds for $\|P-P^{ij}\|_{2k}$, since the difference is $y_i-y_j$ times the difference of the two link sums with their common triple omitted.
	
	Put $U=P-\E P$. Multiplying the identity above by $U^{2k-1}$, using symmetry under each transposition and applying H\"older's inequality, we get
	\[
		3(v-2)\E U^{2k}=\frac12\sum_{i<j}\E\big[(U-U^{ij})(U^{2k-1}-(U^{ij})^{2k-1})\big]\le (2k-1)\|U\|_{2k}^{2k-2}\sum_{i<j}\|P-P^{ij}\|_{2k}^2 .
	\]
	It follows that $\|P\|_{2k}=O(kv)$ and hence, by the exponential series, $\E\exp(c|P|/v)\le2$ for some absolute $c>0$.
	
	Let $q$ be the least power of $3$ with $q\ge\sqrt x$ and $r$ the largest multiple of $q$ at most $x$ with $r/q\equiv3\pmod6$. Then $x-r<6q$. Retain $r/q$ vertical lines in $\mathbb F_q^2$. The nonempty intersections of all affine lines with the retained points have size $q$ or $r/q$ and cover each pair exactly once. Both sizes are $3$ modulo $6$. For any such size $v$, a Steiner triple system on $\mathbb Z_{v/3}\times\mathbb Z_3$ is given by the triples of constant first coordinate and the triples $\{(i,j),(i',j),((i+i')/2,j+1)\}$ for $i\ne i'$. Place a uniformly relabelled copy on each line $\ell$, independently, and take their union as $\mathcal S$.
	
	Fix $z_i=\pm2$, subtract their mean to obtain $y$, and let $y^\ell$ be the restriction of $y$ to $\ell$ minus its mean on $\ell$. Since each point lies on $q+1$ lines, $\sum_\ell\left(\sum_{i\in\ell}y_i\right)^2=q\sum_i y_i^2$. Expanding about the line means and using the formulas for $L,Q$ gives
	\[
	T_{\mathcal S}(y)=\sum_\ell T_\ell(y^\ell)+O\left(\sum_\ell|\ell|+q\sum_i y_i^2\right)=\sum_\ell T_\ell(y^\ell)+O(r^{3/2}).
	\]
	There are at most $q^2+q$ lines, each of size at most $q$. By independence and the exponential bound, for a sufficiently large constant $K$,
	\[
	\PP\left(\sum_\ell|T_\ell(y^\ell)|>Kr^{3/2}\right)\le 2^{q^2+q}\exp(-cKr^{3/2}/q)=o(2^{-r}).
	\]
	Thus one labelling gives $T_{\mathcal S}(y)=O(r^{3/2})$ for all $2^r$ choices of $z$. Adding back the mean gives \eqref{eq:sharp-cubic}, since $L_{\mathcal S}(y)=0$ and $Q_{\mathcal S}(y)=O(r)$.
	
	Now choose such a system $\mathcal S$ of order $n\sim(\sqrt{6m}\,\delta)^{3/7}$. Since $\delta=\Omega(\sqrt m)$ by~\cite{CFKS} and $\delta=o(m^{2/3})$, we have $m^{3/8}=o(n)$, $\delta=o(n^{4/3})$ and $n=o(\sqrt m)$. If $\delta\le\sqrt{6m}/8+4n$, every hypergraph realizing the pair satisfies
	\[
	g(H)\ge\frac{m-f(H)}2=\frac m8-\frac\delta2\ge\frac m8-\frac{\sqrt{6m}}{16}-2n.
	\]
	We may therefore assume that $\delta>\sqrt{6m}/8+4n$. Replace each vertex $i$ of $\mathcal S$ by $A_i,B_i$ and each triple by the four triples containing an even number of $B$-vertices. Denote the resulting system by $J$. Let $\alpha_i,\beta_i$ be the signs of $A_i,B_i$, with respective means $p,v$. Each pair with distinct indices occurs once. Thus, by \eqref{eq:sharp-cubic},
	\begin{equation}\label{eq:sharp-J}
		\begin{aligned}
			L_J&=n(n-1)(p+v),\qquad Q_J\ge\frac{n^2}{2}(p+v)^2-2n,\\
			T_J&=\frac{T_{\mathcal S}(\alpha+\beta)+T_{\mathcal S}(\alpha-\beta)}2
			=\frac{n^2}{6}(p^3+3pv^2)+O(n^{3/2}).
		\end{aligned}
	\end{equation}
	
	Take a new set $D$ of even order such that
	\[
	4\delta-\frac{\sqrt{6m}}2-5n<\frac{n|D|}{2}\le4\delta-\frac{\sqrt{6m}}2-4n .
	\]
	Decompose the complete graph on $D$ into perfect matchings and assign them cyclically to $A_1,\ldots,A_n$, one to each vertex. Join each $A_i$ to every pair in its matching, giving a set $E$ of $n|D|/2$ triples. Each pair in $D$ occurs $n/(|D|-1)+O(1)$ times. Thus, if $w$ is the mean sign on $D$, then
	\[
	Q_E=n|D|pw+\frac{n(|D|^2w^2-|D|)}{2(|D|-1)}+O(|D|^2)=|E|\big((w+p)^2-p^2\big)+O(n),
	\]
	where $|D|=O(\delta/n)=o(n^{1/3})$. Also $Q_E\ge-|E|$, with equality and $Q_J=0$ when the $A_i$ have sign $1$ and all other vertices have sign $-1$. Thus $|E|\le4\delta(J\cup E)\le |E|+2n$.
	
	Add a disjoint system $\mathcal S_0$ satisfying \eqref{eq:sharp-cubic}, taking $x$ such that $x(x-1)/6=m-|E(J)|-|E|-8n$. Since $|E(J)|=2n(n-1)/3$, its order is $n_0=\sqrt{6m}+O(n^2/\sqrt m+m^{1/4})=\sqrt{6m}+o(n)$. There remain $R$ edges to add, where $8n\le R=O(m^{3/4})$. By additivity of maximum cuts, the required excess of these edges satisfies 
	\[
	\frac n2-o(n)\le\delta-\delta(J\cup E)-\frac{n_0-1}{8}\le\frac{5n}{4}+o(n).
	\]
	
	On a vertex set disjoint from those already used, take a Steiner triple system of the largest order $r\equiv3\pmod6$ with $r(r-1)/6\le R$. Add a disjoint matching of the remaining $O(\sqrt R)$ edges. These $R$ edges have excess $O(\sqrt R)=o(n)$. Replace the Steiner triples one by one by disjoint triples on new vertices. Each deletion lowers the maximum cut by at most one and each addition raises it by one. The final matching has excess $R/4\ge2n$. Since $3m/4+\delta$ is an integer, we can stop when the whole system $H$ has $m$ edges and $f(H)=3m/4+\delta$. Let $Z$ be the sum of the signs on $\mathcal S_0$. The last $R$ edges have excess $O(n)$, so by \eqref{eq:score} and \eqref{eq:sharp-J},
	\begin{equation}\label{eq:sharp-Q}
		Q_H\ge-\frac{\sqrt{6m}}2+\frac{Z^2+n^2(p+v)^2}{2}-|E|p^2-O(n).
	\end{equation}
	It suffices to consider $Q_H+|L_H+T_H|\le0$. Then $Z^2+n^2(p+v)^2+|L_H+T_H|=O(\sqrt m+\delta p^2)$. Hence $|L_{\mathcal S_0}|+|L_J|=O(m^{3/4}+\sqrt{m\delta}\,|p|)$ and, by \eqref{eq:sharp-cubic}, $|T_{\mathcal S_0}|=O(m^{3/4}+|Z|^3/\sqrt m)=O(m^{3/4})$. The other $|E|+R$ edges contribute $O(m^{3/4})$ to $L_H+T_H$. Since $|p^3+3pv^2|\ge |p|^3$, \eqref{eq:sharp-J} now gives $n^2|p|^3=O(m^{3/4}+\sqrt{m\delta}\,|p|)$ and $	p^2=O\left({\sqrt m}/{n^{4/3}}+{\sqrt{m\delta}}/{n^2}\right)=O\left({\sqrt m}/{n^{4/3}}\right)$. Thus $|E|p^2=O(\delta\sqrt m/n^{4/3})=O(n)$ by the choice of $n$. Substituting in \eqref{eq:sharp-Q} and using \eqref{eq:score}, we obtain $g(H)\ge m/8-{\sqrt{6m}}/{16}-O(n)$. Identifying one vertex from each nontrivial component of $H$ into a single vertex and deleting isolated vertices gives a connected simple $3$-uniform hypergraph with the same number of edges and the same maximum cut size, without decreasing $g(H)$. Since $n=o(\sqrt m)$, the proposition follows.
\end{proof}

Proposition~\ref{prop:sharp-first} shows that the coefficient $\sqrt6/16$ in the first case of Theorem~\ref{thm:scott} is asymptotically best possible.

\begin{proposition}\label{prop:sharp-second}
	Let $H=K_{2k+1}^{(3)}$ with $m$ edges.
	Then $\delta=k(2k-1)/4=\Theta(m^{2/3})$ and
	\[
	g(H)=\frac m8-\frac k8=\frac m8-\left(\frac{\sqrt[3]{6}}{16}+o(1)\right)m^{1/3}.
	\]
\end{proposition}
\begin{proof}[\bf Proof]
	Clearly, $m=\binom{2k+1}{3}=(4k^3-k)/3$. By convexity of $\binom{j}{3}$ for integers $j\ge0$, a bipartition into sets of sizes $k$ and $k+1$
	attains both $f(H)$ and $g(H)$. Hence
	\[
	\delta=f(H)-\frac{3m}{4}=\frac m4-\binom{k}{3}-\binom{k+1}{3}=\frac{k(2k-1)}4
	\]
	and
	\[
	g(H)=\binom{k+1}{3}=\frac m8-\frac k8.
	\]
	Since $k\sim(3m/4)^{1/3}$, the assertion follows.
\end{proof}
Proposition~\ref{prop:sharp-second} shows that the coefficient $\sqrt[3]{6}/16$ in the second case of Theorem~\ref{thm:scott} and in Theorem~\ref{thm:sharp} is asymptotically best possible.
\begin{proposition}\label{prop:sharp-third}
	There exists an infinite family of simple $3$-uniform hypergraphs with $m^{2/3}\ll\delta\ll m$ such that
	\[
	g(H)\ge\frac m8-\left(\frac23+o(1)\right)\frac{\delta^{3/2}}{\sqrt m}.
	\]
\end{proposition}
\begin{proof}[\bf Proof]
	Let $A,B$ be disjoint sets with $|A|=n$ and $|B|=\lfloor n\sqrt{1+n^{-1/2}/3}\rfloor$. Let $H$ consist of all triples contained in $A$ and all triples meeting $A$ in exactly one vertex. Then
	\[
	m=\binom n3+n\binom{|B|}{2}=\frac{n^3}{6}(4+n^{-1/2}+O(n^{-1})).
	\]
	For a sign vector $x$, let $p,v$ be its averages on $A,B$, respectively, and put $u=p+v$. By the definitions of $L,Q,T$,
	\begin{align}
		\frac{6Q(x)}{n^3}
		&=(3+n^{-1/2})u^2-n^{-1/2}p^2+O(n^{-1}),
		\label{eq:extQ}\\
		\frac{6(L(x)+T(x))}{n^3}
		&=2(3+n^{-1/2})u-n^{-1/2}p
		+p^3+(3+n^{-1/2})pv^2+O(n^{-1}).
		\label{eq:extB}
	\end{align}
	The error terms arise from repeated vertices and are uniform over all sign vectors. Since $(3+n^{-1/2})u^2-n^{-1/2}p^2\ge-n^{-1/2}$, with equality when $(p,v)=(1,-1)$, by \eqref{eq:score} and \eqref{eq:extQ}, $\delta\sim{n^{5/2}}/{24}$. Thus $m^{2/3}\ll\delta\ll m$. Since $|p|\le1$, we have $|L+T|\ge p(L+T)/(3n^{1/4})$. Substituting $v=u-p$ into \eqref{eq:extB} and using \eqref{eq:extQ}, we obtain
	\[
	\begin{aligned}
		\frac6{n^3}(Q+|L+T|)
		&\ge (3+n^{-1/2})
		\left(u^2+\frac{2p(1-p^2)u}{3n^{1/4}}\right)
		+\frac{4p^4}{3n^{1/4}}
		-\frac{1+O(n^{-1/4})}{\sqrt n}p^2
		-O(n^{-1})\\
		&\ge\frac{4p^4}{3n^{1/4}}
		-\frac{4/3+O(n^{-1/4})}{\sqrt n}p^2
		-O(n^{-1})\\
		&\ge-\frac1{3n^{3/4}}-O(n^{-1}),
	\end{aligned}
	\]
	where the last two inequalities follow by completing the square in $u$ and $p^2$, respectively. Consequently, by \eqref{eq:score},
	\[
	\frac m8-g(H)\le\left(\frac1{144}+o(1)\right)n^{9/4}=\left(\frac23+o(1)\right)\frac{\delta^{3/2}}{\sqrt m},
	\]
	where the last equality follows from $m\sim2n^3/3$ and $\delta\sim n^{5/2}/24$.
\end{proof}
Proposition~\ref{prop:sharp-third} shows that the coefficient $2/3$ in the third case of Theorem~\ref{thm:scott} is asymptotically best possible.
\section*{Declaration on the use of AI}
The authors used AI to assist in discussing proof strategies, checking proofs, and improving exposition, and take full responsibility for the results presented in this manuscript.

\end{document}